\pdfoutput=1
\documentclass[a4paper,fleqn]{cas-sc}

\usepackage[numbers,sort&compress]{natbib}

\usepackage{amsmath,amssymb,amsthm}
\usepackage{bm}
\usepackage{enumitem}

\usepackage{caption}
\usepackage{placeins}
\usepackage{xspace}

\newtheorem{theorem}{Theorem}

\newtheorem{proposition}[theorem]{Proposition}
\newtheorem{assumption}{Assumption}
\newdefinition{definition}{Definition}
\theoremstyle{definition}
\newtheorem{remark}{Remark}
\theoremstyle{plain}
\newproof{pf}{Proof}

\newcommand{\uvec}{\mathbf{u}}                 %
\newcommand{\xvec}{\mathbf{x}}                 %
\newcommand{\Uvec}{\mathbf{U}}                 %
\newcommand{\vvec}{\mathbf{v}}                 %
\newcommand{\Svec}{\mathbf{S}}                 %
\newcommand{\Fcal}{\mathbb{F}}                 %
\newcommand{\Th}{\mathcal{T}_h}                %
\newcommand{\Fh}{\mathcal{F}_h}                %
\newcommand{\elem}{\kappa}                     %
\newcommand{\hK}{h_{\kappa}}                   %
\newcommand{\hmax}{h_{\max}}                   %
\newcommand{\bbox}{\mathcal{B}_{\kappa}}       %
\newcommand{\nvec}{\mathbf{n}}                 %
\newcommand{\Poly}{\mathbb{P}}                 %
\newcommand{\Vhp}{V_h^{p}}                     %
\newcommand{\Vvhp}{\mathbf{V}_h^{p}}           %
\newcommand{\jump}[1]{[\![\,#1\,]\!]}
\newcommand{\avg}[1]{\{\!\!\{\,#1\,\}\!\!\}}
\newcommand{\grad}{\nabla}
\newcommand{\dive}{\nabla\!\cdot}
\newcommand{\trans}{^{\top}}
\newcommand{\dd}{\,\mathrm{d}}                 %
\newcommand{\iu}{\mathrm{i}}                   %
\newcommand{\kvec}{\mathbf{k}}                 %

\newcommand{\VULPES}{\texttt{Vulpes}\xspace}

\begin{document}
\let\WriteBookmarks\relax
\def\floatpagepagefraction{1}
\def\textpagefraction{.001}

\shorttitle{Polytopal DG methods for the rotating shallow water equations}
\shortauthors{P.S. Peixoto et al.}

\title[mode = title]{Polytopal discontinuous Galerkin methods for the rotating shallow water equations on polygonal grids}

\author[1]{Pedro S. Peixoto}[orcid=0000-0003-2358-3221]
\cormark[1]
\ead{ppeixoto@usp.br}
\credit{Conceptualization, Methodology, Software, Formal analysis, Investigation, Writing -- original draft, Writing -- review \& editing, Funding acquisition}

\author[1]{Felipe A. V. B. Alves}[orcid=0000-0001-7462-296X]
\ead{fbalves@usp.br}
\credit{Methodology, Software, Investigation, Writing -- review \& editing}

\affiliation[1]{organization={Instituto de Matem\'atica e Estat\'istica, Universidade de S\~ao Paulo},
                addressline={Rua do Mat\~ao 1010},
                city={S\~ao Paulo},
                postcode={05508-090},
                country={Brazil}}

\author[2]{Ivan Fumagalli}[orcid=0000-0001-9256-1398]
\ead{ivan.fumagalli@polimi.it}
\credit{Methodology, Formal analysis, Writing -- review \& editing}

\author[2]{Paola F. Antonietti}[orcid=0000-0002-2138-3878]
\ead{paola.antonietti@polimi.it}
\credit{Conceptualization, Methodology, Formal analysis, Writing -- review \& editing, Funding acquisition}

\affiliation[2]{organization={MOX -- Laboratory for Modeling and Scientific Computing, Dipartimento di Matematica, Politecnico di Milano},
                addressline={Piazza Leonardo da Vinci 32},
                city={Milano},
                postcode={20133},
                country={Italy}}

\cortext[1]{Corresponding author}

\begin{abstract}
We develop polytopal discontinuous Galerkin (PolyDG) methods for geophysical fluid dynamics on general polygonal grids, using the nonlinear rotating shallow water equations in vector-invariant form. The scheme penalizes only the normal component of the mass-flux jump, with face penalties in the energy variables, and leaves the tangential jump to an upwind weak-curl reconstruction of the vorticity. On any polygonal mesh it conserves mass and total absolute vorticity exactly; it is energy stable and preserves a discrete geostrophic balance in the linear regime, and its face penalties dissipate energy, up to projection errors, in the nonlinear regime.

We test the methods on bi-periodic Voronoi meshes that reproduce the irregularity of the quasi-uniform spherical grids of modern atmospheric and oceanic dynamical cores, where low-order finite-volume schemes in current use are sensitive to grid irregularities. Using polynomials of degree $p$ up to four, the depth errors decrease at the formal rate $p+1$ on irregular quasi-uniform and locally refined meshes. The errors change little when the cells are further distorted, and local refinement leaves no visible imprint on an unstable jet. These results support high-order, geometrically flexible PolyDG discretizations for weather and climate models on polygonal spherical grids, with local-in-space representations amenable to massively parallel computing.
\end{abstract}


\maketitle

\section{Introduction}
\label{sec:introduction}

Global models of the atmosphere and ocean rest on a \emph{dynamical core} that
integrates the equations of motion on the sphere, and the choice of horizontal
grid is one of its defining features. The classical latitude--longitude grid
suffers from the convergence of meridians at the poles, the ``pole problem'', whose
narrow polar cells force an explicit time step far smaller than the rest of the
domain would need. To avoid the pole problem altogether, modern dynamical cores increasingly employ
\emph{quasi-uniform} spherical grids built from icosahedral or Voronoi
tessellations, whose cells have nearly uniform size and no polar
singularity~\citep{Williamson2007,staniforth2012horizontal}. Such polygonal
(typically hexagonal--pentagonal Voronoi) grids underpin several research and
operational models, including the Model for Prediction Across
Scales~\citep[MPAS,][]{Skamarock2012}, ICON~\citep{Wan2013},
DYNAMICO~\citep{Dubos2015}, NICAM~\citep{Satoh2008} and
GRIST~\citep{Zhang2019grist}, as well as the emerging Brazilian earth-system
model MONAN~\citep{Monan2024}, which builds on MPAS with locally refined
spherical Voronoi grids. Analogous polygonal control volumes are used in
ocean circulation models such as MPAS-Ocean~\citep{Ringler2013} and
FESOM2~\citep{Danilov2017}.

On these grids the horizontal dynamics are usually discretized with
low-order finite-volume or finite-difference C-grid
schemes~\citep{Ringler2010,Skamarock2012}. While computationally efficient and
locally conservative, such schemes are sensitive to the geometry of the
individual cells, with irregularities of the Voronoi mesh imprinting themselves on the
numerical solution as spurious features (\emph{grid
imprinting}). This can degrade accuracy and, in some configurations, excite
spurious computational
modes~\citep{Gassmann2011,Peixoto2013,Peixoto2016,Weller2012,bell2017numerical,peixoto2018numerical,danilov2019geometric,xie2021challenges}.
Raising the formal order of accuracy of finite-volume schemes on unstructured grids
is possible, but typically requires wide reconstruction stencils spanning several
layers of neighboring cells, which enlarge parallel communication halos and can erode
the data locality that makes these grids attractive at
scale~\citep{weller2008high,chen2014global,subich2018higher,fvm2019}.

Discontinuous Galerkin (DG) methods offer a compact, high-order
alternative~\citep{hesthaven2007nodal}. As finite-element methods with an
element-local polynomial basis and inter-element coupling through numerical fluxes,
they combine high-order accuracy with the data locality of finite volumes,
favorable parallel scalability, and reduced sensitivity to grid irregularity. DG
discretizations of the rotating shallow water equations (RSWE) on the sphere, the standard
testbed for horizontal dynamical cores, were pioneered by Giraldo
and co-workers on quadrilateral grids~\citep{giraldo2002nodal} and subsequently on
triangular grids~\citep{lauter2008discontinuous}, and further developed
in~\citep{giraldo2008study,restelli2009conservative} and
within the Non-hydrostatic Unified Model of the Atmosphere~\citep{Giraldo2013} (see~\citep{nair2011emerging,marras2016review} for overviews). Recent contributions
target triangular~\citep{baldauf2020discontinuous},
latitude--longitude~\citep{szenes2024domain} and
cubed-sphere~\citep{ricardo2024conservation,ricardo2024entropy,montoya2025entropy}
grids, with increasing emphasis on entropy-stable and well-balanced
formulations~\citep{zhang2025wellbalanced}, while an extensive parallel
literature develops DG for regional and coastal shallow-water
flows~\citep{dawson2002discontinuous,karna2018thetis} and for adaptive atmospheric
models~\citep{tumolo2015semi,orlando2023imex} on triangular or quadrilateral meshes.
Across this body of work, however, the grids remain logically quadrilateral or
triangular.

Independently, the last decade has seen intense development of DG methods on general
\emph{polytopal} meshes (arbitrary polygons in two dimensions and polyhedra in
three), hereafter named \emph{PolyDG}~\citep{cangiani2014hp,antonietti2016review,antonietti2021high}.
By admitting elements of essentially arbitrary shape and number of faces, PolyDG
methods provide precisely the geometric flexibility required by Voronoi grids. They
are supported by a mature $hp$-convergence and stability
theory~\citep{cangiani2014hp,antonietti2022mathematical,antonietti2022stability} and
by efficient quadrature-free integration rules tailored to
polytopes~\citep{antonietti2018fast,radley2024quadrature}, and they build on the
classical DG theory for hyperbolic problems on general
meshes~\citep{brezzi2004discontinuous,di2011mathematical}. PolyDG has been applied
to linear wave propagation in
seismology~\citep{antonietti2018high,antonietti2023discontinuous} and, more
recently, to nonlinear and to unsteady problems: a nonlinear
scalar acoustic wave equation~\citep{antonietti2020high}; nonlinear reaction--diffusion
transport in neurodegeneration~\citep{corti2024structure}; and nonlinear
thermo-hydro-mechanical~\citep{Bonetti2024} and unsteady Stokes/poroelastic
flow~\citep{antonietti2024polytopal,botti2025poroelasticity} coupling. These,
however, rely on interior-penalty or mixed saddle-point discretizations suited
to diffusive and elliptic-type operators. DG methods on polygonal elements have also
been applied to nonlinear hyperbolic systems, on moving Voronoi
meshes~\citep{gaburro2020high} and on agglomerated meshes for compressible
flows~\citep{bassi2012agglomeration}, but not to geophysical flows, whose
discretizations must also respect geostrophic balance and the vortical dynamics, nor
to the RSWE in particular.

Structure-preserving discretizations on Voronoi and other polygonal grids include
finite-volume, mimetic, mixed finite-element and semi-Lagrangian
schemes~\citep{Ringler2010,Thuburn2012,thuburn2015primal,korn2018conservative,lee2018mixed,bergami2023highorder},
but none of them is of discontinuous Galerkin type. The closest DG formulation is the
nodal, collocated vector-invariant scheme of~\citep{ricardo2024conservation} on
cubed-sphere grids, which inspired the energy-conjugate normal mass-flux penalty and
the weak curl used here. The present scheme differs in its modal bases on arbitrary
polygons with exact integration and in the upwind trace of the weak curl.

In this paper we develop polytopal discontinuous Galerkin methods for the
nonlinear rotating shallow water equations on polygonal grids. As an
intermediate step towards the sphere, we work on the bi-periodic plane with
Voronoi meshes that reproduce the cell-to-cell distortions of
quasi-uniform spherical grids, so that the discretization can be assessed in
isolation from the additional complications of spherical geometry.

The main contributions are the following.
\begin{enumerate}[topsep=2pt,itemsep=2pt,label=(\roman*)]
\item A PolyDG formulation of the nonlinear RSWE in vector-invariant form on
arbitrary polygonal meshes, with energy-conjugate face penalties scaled by a
local HLL coefficient, a momentum penalty on the normal mass-flux jump only, and an
upwind weak-curl vorticity reconstruction that acts on the tangential jump.
\item Proofs, on any polygonal mesh, of mass and total absolute vorticity conservation,
of energy stability of the linearized scheme for every penalty parameter, of exact
linear geostrophic balance for continuous streamfunctions, and of a bound on the
nonlinear penalty dissipation up to a projection defect
(Propositions~\ref{prop:mass}--\ref{prop:geobalance}, Section~\ref{sec:conservation}).
\item A numerical assessment in the open-source C++ PolyDG library \VULPES on Voronoi
meshes that mimic quasi-uniform and locally refined spherical grids, showing its robustness to grid irregularity. 
\end{enumerate}

Standard benchmarks, including geostrophically balanced and
barotropically unstable jets~\citep{peixoto2019semi} and a stationary vortex
in gradient-wind balance~\citep{chertock2018wellbalanced}, are used
throughout, alongside small-amplitude tests verifying that the nonlinear
scheme recovers the known linear wave theory, for geostrophic adjustment and balance and for
inertia--gravity dispersion, in the appropriate limit.

The remainder of the paper is organized as follows. Section~\ref{sec:model} presents the model
problem, the nonlinear rotating shallow water equations on the $f$-plane, with their invariants
and their linear regime. Section~\ref{sec:polydg} describes the numerical discretization:
mesh assumptions, discrete spaces and formulation, quadrature on polygonal cells, time
integration, and the conservation and energy estimates. Section~\ref{sec:software} describes the
software and the Voronoi mesh families used in the experiments, and
Section~\ref{sec:experiments} reports the numerical experiments on bi-periodic Voronoi grids.
Section~\ref{sec:conclusions} draws conclusions and outlines perspectives towards spherical
dynamical cores, and Appendix~\ref{app:qfree} compares the cost of quadrature-free and
sub-triangulated assembly.

\section{Model problems}
\label{sec:model}
In this section we introduce the model problems under investigation---namely the nonlinear rotating shallow water problem and its linearized version---and the system invariants.

\label{sec:rswe}
We consider the rotating shallow water equations (RSWE) in a rectangular domain
$\Omega=(0,L_x)\times(0,L_y)$ with bi-periodic boundary conditions, i.e.\ in the
flat two-torus. This planar setting retains the features of the spherical problem of interest (rotation, gravity waves, geostrophic balance and nonlinear vortical dynamics) without the
geometric complications of the sphere. Rotation is modeled through the $f$-plane
approximation, with a constant Coriolis parameter $f$.

\paragraph{Flux (conservative) form.}
Let $\eta=\eta(\xvec,t)>0$ denote the fluid depth, $\uvec=(u,v)\trans$ the
horizontal velocity, $g$ the gravitational acceleration and $b=b(\xvec)$ a
prescribed bottom topography. The RSWE in conservative form are
\begin{subequations}\label{eq:swe-flux}
\begin{align}
\partial_t \eta + \dive(\eta\uvec) &= 0, \label{eq:swe-flux-cont}\\
\partial_t (\eta\uvec) + \dive\!\big(\eta\,\uvec\otimes\uvec + \tfrac12 g \eta^2\,\mathbb{I}_2\big)
   &= -\,f\,(\eta\uvec)^{\perp} - g \eta\,\grad b, \label{eq:swe-flux-mom}
\end{align}
\end{subequations}
where $\mathbb{I}_2$ is the $2\times2$ identity, $(\eta\uvec)^{\perp}=(-\eta v,\,\eta u)\trans$
encodes the Coriolis acceleration, and $\eta\uvec\otimes\uvec+\tfrac12 g\eta^2\mathbb{I}_2$ is the momentum flux
tensor. Collecting the conserved variables into the state vector
$\Uvec=(\eta,\,\eta\uvec)\trans=(\eta,\,\eta u,\,\eta v)\trans$, system~\eqref{eq:swe-flux} is a
first-order hyperbolic balance law
\begin{equation}\label{eq:cons-law}
\partial_t \Uvec + \dive \Fcal(\Uvec) = \Svec(\Uvec),
\qquad \xvec\in\Omega,\ t>0,
\end{equation}
with flux $\Fcal(\Uvec)=\big(\eta\uvec\,;\ \eta\,\uvec\otimes\uvec+\tfrac12 g \eta^2\mathbb{I}_2\big)$
and source $\Svec(\Uvec)=\big(0\,;\ -f(\eta\uvec)^{\perp}-g\eta\grad b\big)$. The problem
is closed with periodic initial data $\Uvec(\cdot,0)=\Uvec_0$. 

\paragraph{Vector-invariant form.}
For smooth solutions, the equivalent vector-invariant form exposes the roles of
vorticity and energy. We adopt it for the
nonlinear solver used in our experiments, following~\citep{ricardo2024conservation},
\begin{subequations}\label{eq:swe-vecinv}
\begin{align}
\partial_t \eta + \dive(\eta\uvec) &= 0,\\
\partial_t \uvec + (\zeta+f)\,\uvec^{\perp} + \grad B &= 0,
\end{align}
\end{subequations}
where $\zeta=\partial_x v-\partial_y u$ is the relative vorticity and
$B=g(\eta+b)+\tfrac12|\uvec|^2$ is the Bernoulli function. 

\paragraph{Invariants.}
\label{sec:invariants}
For smooth solutions on the bi-periodic domain with a time-independent bottom, the
RSWE conserve the total mass, energy and the whole family of potential-vorticity
Casimirs~\citep{shepherd1990symmetries},
\begin{equation}\label{eq:invariants}
M=\int_\Omega \eta\,\dd\xvec,\quad
E=\int_\Omega\!\Big(\tfrac12 \eta|\uvec|^2+\tfrac12 g \eta^2+g\eta b\Big)\dd\xvec,\quad
\mathcal{C}_\Phi=\int_\Omega \eta\,\Phi(q)\,\dd\xvec,
\end{equation}
for any $\Phi\in C^1(\mathbb{R})$, where $q=(\zeta+f)/\eta$ is the potential
vorticity, materially conserved by the flow, and the choice $\Phi(q)=\tfrac12 q^2$ gives the
potential enstrophy $\mathcal{Z}=\int_\Omega\tfrac12 \eta q^2\,\dd\xvec$. The variational
derivatives of the energy, $\delta E/\delta\eta=B$ and $\delta E/\delta\uvec=\eta\uvec$, enter
the numerical fluxes of Section~\ref{sec:formulation}.

\paragraph{Linear regime.}
\label{sec:linear}
Linearizing \eqref{eq:swe-vecinv} about a state of rest $(\eta,\uvec)=(H,\mathbf 0)$
with mean depth $H$ and flat bottom ($b\equiv0$) yields, for the perturbations $(\eta',\uvec')$,
\begin{equation}\label{eq:swe-lin}
\partial_t \eta' + H\,\dive\uvec' = 0,\qquad
\partial_t \uvec' + f\,(\uvec')^{\perp} + g\,\grad \eta' = 0 .
\end{equation}
Plane-wave solutions $\propto e^{\iu(\kvec\cdot\xvec-\omega t)}$ satisfy
$\omega\,(\omega^2-f^2-gH|\kvec|^2)=0$, i.e.\ a stationary (geostrophic) mode and a
pair of inertia--gravity (Poincar\'e) waves with $\omega^2=f^2+gH|\kvec|^2$, where
$c=\sqrt{gH}$ is the gravity-wave speed. Linearizing instead about a constant state
$(H,\uvec_0)$, and dropping the unbalanced term $f\uvec_0^{\perp}$,
adds the
advective operator $\uvec_0\cdot\grad$ to this system.

\section{Numerical discretization}
\label{sec:polydg}
In this section we introduce the discrete formulation.
\subsection{Polygonal meshes and assumptions}
\label{sec:meshes}

Let $\Th=\{\elem\}$ be a decomposition of $\Omega$ into open, disjoint polygonal
elements $\elem$ such that $\overline\Omega=\bigcup_{\elem\in\Th}\overline\elem$,
with the two-torus identification of $\partial\Omega$. In our experiments, $\Th$ is
a Voronoi tessellation, but the method is defined for arbitrary polygonal
meshes. For each element we write $\hK=\mathrm{diam}(\elem)$ and $|\elem|$ for its
area, and set the mesh size $\hmax=\max_{\elem\in\Th}\hK$.

Following the polytopal DG terminology~\citep{cangiani2014hp,antonietti2022mathematical},
a \emph{face} is a planar segment shared by the boundaries of two elements. We
call \emph{edge} a geometric side of a polygon: when such an edge is met by
several neighbors, it is split into one face for each neighboring element. We
denote by $\Fh$ the set of all faces. In the bi-periodic domain, every face is
interior and shared by exactly two elements.

The $hp$-convergence theory of PolyDG methods rests on the following polytopic-regularity
assumption.

\begin{assumption}[Polytopic regularity]\label{ass:regularity}
For every element $\elem\in\Th$ there are non-overlapping triangles $T_\elem^F\subseteq\elem$,
one for each face $F\subset\partial\elem$ and having $F$ as a side, such that
$\hK\lesssim|T_\elem^F|/|F|$ uniformly in $\Th$.
\end{assumption}

Assumption~\ref{ass:regularity} does not require the triangles to be shape-regular, so it
admits elements with many faces and with faces much shorter than the element. Together with a
covering of the mesh by a possibly different collection of shape-regular simplices of comparable size, it gives the trace and
inverse inequalities and the approximation estimates on which the convergence theory
rests~\citep{cangiani2014hp,antonietti2022mathematical}.

\subsection{Discrete spaces and formulation}
\label{sec:formulation}

\paragraph{Discrete spaces.}
For a polynomial degree $p\ge0$ we approximate each scalar field in the broken
polynomial space
\begin{equation}\label{eq:dgspace}
\Vhp=\big\{\,v\in L^2(\Omega):\ v|_{\elem}\in\Poly^{p}(\elem)\ \ \forall\elem\in\Th\,\big\},
\end{equation}
where $\Poly^{p}(\elem)$ is the space of polynomials of total degree at most $p$
restricted to $\elem$, of dimension $N_p=\tfrac12(p+1)(p+2)$. We write
$\|v\|_{L^2(D)}:=\big(\int_D |v|^2\big)^{1/2}$ for the standard $L^2$ norm on a
domain $D$ (an element, $\Omega$, or a face $F\in\Fh$), and $(v,w)_D:=\int_D v\,w$ for the corresponding inner product, with the
dot product for vector fields, written $(\cdot,\cdot)_{\elem}$ on an element and
$\langle\cdot,\cdot\rangle_{\partial\elem}$ on its boundary. In the case $D=\Omega$, we drop the domain indication: $\|v\|:=\|v\|_{L^2(\Omega)}$.

The discrete depth $\eta_h$ is sought in $\Vhp$ and the discrete velocity $\uvec_h=(u_h,v_h)$ in
$\Vvhp:=[\Vhp]^{2}$. For each element, $\bbox$ denotes the
smallest Cartesian bounding box containing $\elem$. The basis is built from
tensor-product Legendre polynomials on $\bbox$, orthonormalized with respect to
the $L^2(\bbox)$ inner product. This bounding-box construction improves the
conditioning of the local mass and stiffness matrices, making it largely independent of the
size of $\elem$~\citep{cangiani2014hp}.

Orthonormality holds on $\bbox$ but not, in general, on $\elem$ itself. The
local mass block is therefore not diagonal and must be assembled and inverted as
described in Section~\ref{sec:time}. We adopt this \emph{modal} construction
because general polygons carry no canonical set of interpolation nodes. The local
approximation is $\eta_h|_{\elem}=\sum_{n=1}^{N_p}\widehat{\eta}_{\elem,n}(t)\,\varphi_{\elem,n}$
(and analogously for $u_h,v_h$), with $\{\varphi_{\elem,n}\}$ the bounding-box
Legendre basis.

\paragraph{Semi-discrete formulation.}
The continuity equation of~\eqref{eq:swe-vecinv} is a flux-form scalar
conservation law, an instance of the general template~\eqref{eq:cons-law}
with $\Uvec=\eta$, $\Fcal(\Uvec)=\eta\uvec$, $\Svec\equiv0$. The momentum
equation, by contrast, is not in divergence form, so it is discretized
directly from~\eqref{eq:swe-vecinv} rather than from this template.

Fix $\elem\in\Th$ and $\phi_h\in\Poly^{p}(\elem)$. Multiplying the continuity
equation by $\phi_h$, integrating over $\elem$ and applying the divergence
theorem gives
\[
\int_{\elem}\!\partial_t\eta_h\,\phi_h\dd\xvec
-\int_{\elem}\!\eta_h\uvec_h\cdot\grad\phi_h\dd\xvec
+\int_{\partial\elem}\!\widehat{\eta\uvec}\cdot\nvec_{\elem}\;\phi_h\dd s = 0,
\]
where $\nvec_{\elem}$ is the outward unit normal of $\elem$ and
$\widehat{\eta\uvec}=\widehat{\eta\uvec}(\eta_h^{\pm},\uvec_h^{\pm})$ is a single-valued
numerical flux providing the inter-element coupling. Each face $F\in\Fh$ is shared by two
elements $\elem^{+}$ and $\elem^{-}$, since $\Omega$ is bi-periodic. On $F$ we denote by
$\phi^{\pm}$ the traces from $\elem^{\pm}$, by $\nvec^{\pm}$ the outward unit normals of
$\elem^{\pm}$, so that $\nvec^{+}=-\nvec^{-}$, and by
$\mathbf t^{\pm}=(\nvec^{\pm})^{\perp}=(-n^{\pm}_y,n^{\pm}_x)$ the counterclockwise unit tangents
of $\partial\elem^{\pm}$. Accordingly, $\nvec_{\elem}$ and the counterclockwise unit tangent
$\mathbf t_{\elem}=\nvec_{\elem}^{\perp}$ of $\partial\elem$ coincide with $\nvec^{\pm}$ and
$\mathbf t^{\pm}$ on each face of $\elem$. Following the polytopal DG
literature~\citep{brezzi2004discontinuous,cangiani2014hp,antonietti2022mathematical}, we define
the average and the jumps
\begin{equation}\label{eq:jumpavg}
\begin{aligned}
&\avg{\phi}=\tfrac12(\phi^{+}+\phi^{-}),\qquad
\jump{\phi}=\phi^{+}\nvec^{+}+\phi^{-}\nvec^{-},\\
&\jump{\mathbf w}_n=\mathbf w^{+}\!\cdot\nvec^{+}+\mathbf w^{-}\!\cdot\nvec^{-},\qquad
\jump{\mathbf w}_t=\mathbf w^{+}\!\cdot\mathbf t^{+}+\mathbf w^{-}\!\cdot\mathbf t^{-},
\end{aligned}
\end{equation}
for scalar $\phi$ and vector-valued $\mathbf w$, with $\avg{\cdot}$ applied componentwise to
vectors. The jump of a scalar is a vector, the normal and tangential jumps of a vector are scalars,
and none of them depends on which of the two elements is labeled $\elem^{+}$. Summing over the
elements and using the single-valued face flux yields the broken weak form: find
$\eta_h(t)\in\Vhp$ such that
\begin{equation}\label{eq:dg-weak-eta}
\sum_{\elem\in\Th}\int_{\elem}\!\partial_t\eta_h\,\phi_h\dd\xvec
-\sum_{\elem\in\Th}\int_{\elem}\!\eta_h\uvec_h\cdot\grad\phi_h\dd\xvec
+\sum_{F\in\Fh}\int_{F}\!\widehat{\eta\uvec}\cdot\jump{\phi_h}\dd s = 0,
\qquad\forall\phi_h\in\Vhp.
\end{equation}

The momentum equation is treated the same way. Multiplying
$\partial_t\uvec+(\zeta+f)\uvec^{\perp}+\grad B=0$ by $\vvec_h\in[\Poly^{p}(\elem)]^2$, integrating
only the gradient term by parts on $\elem$, and summing over $\elem\in\Th$ as above
gives: find $\uvec_h(t)\in\Vvhp$ such that
\begin{equation}\label{eq:dg-weak-mom}
\sum_{\elem\in\Th}\int_{\elem}\!\partial_t\uvec_h\cdot\vvec_h\dd\xvec
=-\sum_{\elem\in\Th}\int_{\elem}\!(\zeta_h+f)\,\uvec_h^{\perp}\cdot\vvec_h\dd\xvec
+\sum_{\elem\in\Th}\int_{\elem}\!B_h\,\dive\vvec_h\dd\xvec
-\sum_{F\in\Fh}\int_{F}\!\widehat{\mathcal M}(\vvec_h)\dd s,
\qquad\forall\vvec_h\in\Vvhp,
\end{equation}
with $B_h=g(\eta_h+b)+\tfrac12|\uvec_h|^2$ the discrete Bernoulli function,
$\zeta_h$ the discrete relative vorticity (defined below), and
$\widehat{\mathcal M}(\vvec_h)$ the single-valued momentum face flux tested against $\vvec_h$,
which replaces $B_h\,\vvec_h\!\cdot\nvec_{\elem}$ on $\partial\elem$. Integrating by parts once more on each
element recovers the equivalent strong forms, where the boundary term
carries only the difference between the interior and numerical fluxes, as
in~\citep{brezzi2004discontinuous,hesthaven2007nodal}.

\paragraph{Numerical fluxes.}
We use central fluxes supplemented by a nonnegative, facewise constant face-dissipation
coefficient $\alpha$, specified below, and write $\mathbf F_h:=\eta_h\uvec_h$ for the discrete
mass flux. On a face $F$, let $\bar\psi_F^{\pm}=|F|^{-1}\int_F\psi^{\pm}\dd s$
denote the face means of the two traces of a generic $\psi$ and
$\bar\eta_F=\tfrac12(\bar\eta_F^{-}+\bar\eta_F^{+})$. The depth flux and the scalar Bernoulli flux are
\begin{align}
\widehat{\eta\uvec}&=\avg{\mathbf F_h}+\frac{\alpha}{g}\,\jump{B_h},\label{eq:rusanov}\\
\widehat B&=\avg{B_h}+\frac{\alpha}{\bar\eta_F}\,\jump{\mathbf F_h}_n.\label{eq:normal-penalty}
\end{align}
The momentum face integrand in~\eqref{eq:dg-weak-mom} is
\begin{equation}\label{eq:momentum-flux}
\widehat{\mathcal M}(\vvec_h)=\widehat B\,\jump{\vvec_h}_n
+\tau\,\frac{\alpha}{\bar\eta_F}\,\jump{\mathbf F_h}_t\,\jump{\vvec_h}_t,
\end{equation}
where $\tau\in\{0,1\}$ selects the momentum penalty. The jump of the mass flux has a normal
and a tangential part, and with the tensor jump
$\jump{\mathbf w}_{\otimes}=\mathbf w^{+}\otimes\nvec^{+}+\mathbf w^{-}\otimes\nvec^{-}$ its
penalty splits as
$\jump{\mathbf F_h}_{\otimes}:\jump{\vvec_h}_{\otimes}
=\jump{\mathbf F_h}_n\jump{\vvec_h}_n+\jump{\mathbf F_h}_t\jump{\vvec_h}_t$.
With $\tau=1$ the momentum penalty acts on the full mass-flux jump, one Cartesian component at a
time, which is the natural first choice and which we call the full Cartesian penalty. With
$\tau=0$ it acts only on the normal part $\jump{\mathbf F_h}_n$, through~\eqref{eq:normal-penalty},
and we call it the normal penalty. The scheme of this paper uses the normal
penalty, for the reasons given after the vorticity reconstruction below. Each equation's flux
is penalized by the jump of that equation's energy-conjugate variable, $B_h$ for the depth flux
and $\mathbf F_h$ for the Bernoulli flux, so each penalty uses the flux variable of the other
equation. This is the analogue for the variables $(\eta,\uvec)$ of the
entropy-variable dissipation of entropy-stable shallow water
schemes~\citep{tadmor1987numerical,fjordholm2011wellbalanced,gassner2016wellbalanced,wintermeyer2017entropy,ricardo2024conservation}.
We refer to this pairing as \emph{energy-conjugate} penalization. The factors $1/g$ and $1/\bar\eta_F$ give
each penalty the units of its flux, and in the linear regime, where
$B_h=g\eta_h$ and $\mathbf F_h=H\uvec_h$, the penalties reduce exactly
to the classical same-variable penalties, $\alpha\jump{\eta_h}\cdot\jump{\phi_h}$ in the
continuity equation and, in the momentum equation,
$\alpha\jump{\uvec_h}_{\otimes}:\jump{\vvec_h}_{\otimes}$ for $\tau=1$ and
$\alpha\jump{\uvec_h}_n\jump{\vvec_h}_n$ for $\tau=0$.

The coefficient $\alpha$ is a local wave speed scaled by a dimensionless stabilization parameter
$\beta\ge0$. With $c^{\pm}=\sqrt{g\bar\eta_F^{\pm}}$ the one-sided gravity-wave speeds, three
choices are natural,
\begin{align}
\alpha_{\mathrm{grav}}&=\frac{\beta}{2}\sqrt{g\bar\eta_F},\notag\\
\alpha_{\mathrm{LLF}}&=\frac{\beta}{2}\max_{\pm}\big(|\bar{\uvec}_F^{\pm}\!\cdot\nvec^{+}|+c^{\pm}\big),\notag\\
\alpha_{\mathrm{HLL}}&=\beta\,\frac{|s_Ls_R|}{s_R-s_L},\qquad
s_L=\min_{\pm}\big(\bar{\uvec}_F^{\pm}\!\cdot\nvec^{+}-c^{\pm}\big),\quad
s_R=\max_{\pm}\big(\bar{\uvec}_F^{\pm}\!\cdot\nvec^{+}+c^{\pm}\big).\label{eq:hll}
\end{align}
All three are unchanged if $\nvec^{+}$ is replaced by $\nvec^{-}$, which swaps $s_L$ and $-s_R$.
Here $\alpha_{\mathrm{grav}}$ keeps only the gravity-wave speed, $\alpha_{\mathrm{LLF}}$ is the classical local
Lax--Friedrichs (Rusanov) coefficient, which adds the normal velocity, and
$\alpha_{\mathrm{HLL}}$ is the dissipation coefficient of the local HLL (Harten--Lax--van Leer)
flux~\citep{harten1983upstream,toro1997riemann}, with $\alpha_{\mathrm{HLL}}=0$ if
$s_R\le s_L$, which is possible only in the limit $\bar\eta_F^{\pm}\to0$. Linearized about the
state of rest, where both face depths equal $H$, the three coincide, $\alpha=\tfrac{\beta}{2}c$ with
$c=\sqrt{gH}$. For equal one-sided states, $c^{+}=c^{-}$, and if $|\uvec_h\!\cdot\nvec^{+}|\le c^{+}$, then
$\alpha_{\mathrm{HLL}}=\alpha_{\mathrm{grav}}\big(1-(\uvec_h\!\cdot\nvec^{+}/c^{+})^2\big)$ is the smallest of
the three whenever the normal velocity is nonzero, thus $\alpha=\alpha_{\mathrm{HLL}}$ is adopted
in all experiments of Section~\ref{sec:experiments}. The central choice ($\beta=0$) conserves energy in the linear
regime, but the nonlinear scheme needs a positive $\beta$ (Section~\ref{sec:exp-jet}).
Since they depend on the
face means of $\eta_h^{\pm}$ and $\uvec_h^{\pm}$, $\alpha$, $\alpha/g$ and
$\alpha/\bar\eta_F$ are facewise constant for every choice, so the square root acts on a scalar and
the face integrands remain polynomial.

\paragraph{Rotational term.}
The choice of the vector-invariant form~\eqref{eq:dg-weak-mom} partially simplifies the numerical flux in the momentum equation. Indeed, in the flux form~\eqref{eq:swe-flux}, the momentum equation contains the tensor flux $\eta\uvec\otimes\uvec+\tfrac12
g\eta^2\mathbb{I}_2$, whose numerical flux would couple all components of the state at every face. In
the vector-invariant form~\eqref{eq:dg-weak-mom}, instead, the only face flux of the momentum equation is
the scalar Bernoulli flux $\widehat B$, treated like the depth flux, while the rotational term
$(\zeta_h+f)\uvec_h^{\perp}$ only entails a volume integral, with no face term of its own once
$\zeta_h$ is known. This treatment of the vortical and energy terms follows the vector-invariant DG
formulation of~\citep{ricardo2024conservation} and the conservative discretization of the RSWE on
unstructured grids~\citep{Ringler2010}.

The simplest discrete relative vorticity is defined element-wise by
differentiating the modal expansion directly:
\begin{equation}\label{eq:vort-elementwise}
\zeta_h|_{\elem}=\partial_x v_h-\partial_y u_h\ \in\ \Poly^{p-1}(\elem).
\end{equation}

Testing~\eqref{eq:vort-elementwise} against $\phi_h$ and integrating by parts moves the
derivatives from $\uvec_h$ onto $\phi_h$, producing a boundary term carrying $\elem$'s own
trace of $\uvec_h\!\cdot\mathbf t_{\elem}$. Using that one-sided trace recovers~%
\eqref{eq:vort-elementwise} exactly, while replacing it, as for the numerical
fluxes, by a single-valued numerical trace
$\uvec_h^{\gamma}$ gives a
different but equally valid reconstruction, the weak curl,
\begin{equation}\label{eq:weakcurl}
(\zeta_h,\phi_h)_{\elem}=-(\uvec_h,\grad^{\perp}\phi_h)_{\elem}
+\langle\phi_h,\uvec_h^{\gamma}\!\cdot\mathbf t_{\elem}\rangle_{\partial\elem},
\qquad\forall\phi_h\in\Poly^{p}(\elem),
\end{equation}
where $\grad^{\perp}\phi=(-\partial_y\phi,\partial_x\phi)$,
and the numerical trace blends
the face average with the upwind trace, with weight $\gamma\ge0$,
\begin{equation}\label{eq:upwind-trace}
\uvec_h^{\gamma}=(1-\gamma)\avg{\uvec_h}+\gamma\,\uvec_h^{\mathrm{up}}
=\avg{\uvec_h}+\frac{\gamma}{2}\big(\uvec_h^{\mathrm{up}}-\uvec_h^{\mathrm{down}}\big),
\end{equation}
where, on each face $F$, $\uvec_h^{\mathrm{up}}=\uvec_h^{\pm}$ and
$\uvec_h^{\mathrm{down}}=\uvec_h^{\mp}$, with the sign for which $\int_F\avg{\uvec_h}\!\cdot\nvec^{\pm}\dd s>0$. The
upwind trace thus comes from the element that the mean flow across $F$ leaves. The upwind side is chosen
once per face, from the mean normal velocity, so the same side is upwind at every point of $F$ and
$\uvec_h^{\gamma}$ is single-valued on $F$ and polynomial along it, which keeps
the face integrand in~\eqref{eq:weakcurl} polynomial and hence exactly integrable by
quadrature. The parameter $\gamma$ plays for the
vorticity the role $\beta$ plays for the fluxes, with $\gamma=0$ giving the average
trace used in~\citep{ricardo2024conservation} and $\gamma=1$ the upwind trace. The weak curl
requires one face loop of its own,
unlike~\eqref{eq:vort-elementwise}.

\paragraph{Choice of the scheme.}
The scheme adopted in this work combines the normal penalty, namely $\tau=0$ in~\eqref{eq:momentum-flux},
with the upwind weak curl \eqref{eq:weakcurl} with $\gamma=1$, and the coefficient
$\alpha_{\mathrm{HLL}}$. The tangential mass-flux jump is thus not penalized, and enters the scheme
only through the upwind trace of the weak curl.

Linearized about rest, the normal Jacobian of~\eqref{eq:swe-lin} has eigenvalues $\pm c$ and $0$.
The upwind (Roe) flux of this system damps $\eta$ and the normal velocity with the coefficient $c/2$
and leaves the tangential velocity, the zero-speed mode that carries geostrophic balance, undamped,
and with $\beta=1$ the normal penalty is exactly this flux. The full Cartesian penalty scheme,
$\tau=1$ with the element-wise vorticity~\eqref{eq:vort-elementwise}, also damps the zero-speed
mode, and in our experiments it needed larger values of $\beta$ to keep grid-scale noise under
control and was more dissipative. Instead, in the linearization about a moving state, the tangential velocity is carried across
the faces by the flow, and the weak curl upwinds it through the trace~\eqref{eq:upwind-trace}.

\subsection{Quadrature on polygonal cells}
\label{sec:quadfree}

Assembling~\eqref{eq:dg-weak-eta}--\eqref{eq:dg-weak-mom} requires integrals over the polygonal
elements and their faces. The general-purpose route, which applies whether or not the integrand
is polynomial, sub-triangulates each element $\elem$ and applies on each sub-triangle a standard
rule chosen from the polynomial degree of the integrand, so that polynomial integrands are
integrated exactly.

For polynomial integrands specifically, an alternative integrates exactly
without numerical quadrature points, by repeated reduction to the boundary, following~\citep{antonietti2018fast}
and, for transport operators,~\citep{radley2024quadrature}. For a monomial
$m(\xvec)=x^{a}y^{b}$ of degree $a+b$, Euler's identity combined with the
divergence theorem reduces the volume integral to a sum of face integrals,
\begin{equation}\label{eq:qfree}
\int_{\elem} m\,\dd\xvec
=\frac{1}{2+a+b}\sum_{F\subset\partial\elem}(\xvec_F\cdot\nvec_{\elem})\!\int_{F} m\,\dd s ,
\end{equation}
where $\nvec_{\elem}$ is the outward unit normal of $\elem$ on $F$ and $\xvec_F$ is any fixed point of $F$. Each face integral is in turn reduced
by the same argument in one dimension to a closed-form expression in the face
endpoints, so every polynomial volume and face form is evaluated exactly, without
sub-triangulation.

Quadrature-free assembly pays off for bilinear forms, which depend on the mesh geometry only,
and the scheme uses it for the mass matrices, assembled once at set-up. The nonlinear residual,
whose integrands are products of discrete fields that change at every stage, is assembled by
sub-triangulation (Appendix~\ref{app:qfree}).

\subsection{Time integration}
\label{sec:time}

The semi-discrete method~\eqref{eq:dg-weak-eta}--\eqref{eq:dg-weak-mom} is a
system of ordinary differential equations
\begin{equation}\label{eq:mol}
\mathsf{M}\,\frac{\dd\widehat{\mathbf w}}{\dd t}=\mathsf{R}(\widehat{\mathbf w}),
\end{equation}
for the combined vector $\widehat{\mathbf w}$ of modal coefficients of
$\eta_h$ and $\uvec_h$, where $\mathsf{M}$ is the
mass matrix and $\mathsf{R}$ collects the volume, flux and source contributions.
Since the DG spaces are discontinuous and the mesh is stationary, $\mathsf{M}$ is block-diagonal,
with one small block per element, and it is assembled and factorized once, before time
stepping, while $\mathsf{R}$ is evaluated matrix-free at every stage.

We integrate~\eqref{eq:mol} in time with the classical explicit fourth-order Runge--Kutta
method (RK4), with a time step that follows the explicit CFL condition of the gravity waves,
\begin{equation}\label{eq:cfl}
\Delta t \le C_{\mathrm{CFL}}\,\frac{\min_{\elem}\hK}{(2p+1)\,c},
\qquad c=\sqrt{gH},
\end{equation}
with $\hK$ the element diameter of Section~\ref{sec:meshes} and $c$ the gravity-wave speed at
the reference depth. We take the largest step below this bound that divides the output
interval, with $C_{\mathrm{CFL}}=0.4$, an empirical value that is stable in every experiment, or
$0.1$ where a smaller time error is wanted. The flow
speed and the depth variation, which raise the largest signal speed $|\uvec|+\sqrt{g\eta}$ to
about $1.3c$ in the experiments, are absorbed into $C_{\mathrm{CFL}}$. The degree factor $2p+1$
is the classical RKDG heuristic~\citep{cockburn1998introduction}, also used for the
vector-invariant shallow water DG-SEM of~\citep{ricardo2024conservation}.

\subsection{Conservation and energy estimates}
\label{sec:conservation}

Throughout this section $\tau=0$ in~\eqref{eq:momentum-flux}, so the momentum face integrand is
$\widehat B\,\jump{\vvec_h}_n$ with the normal penalty~\eqref{eq:normal-penalty}. None of the results
below requires Assumption~\ref{ass:regularity} or convex elements, which matter only for the
time-step restriction and for convergence estimates.
The weak forms~\eqref{eq:dg-weak-eta}--\eqref{eq:dg-weak-mom} are integrated exactly and admit
only test functions in $\Vhp$. An energy argument therefore closes exactly when its multipliers
lie in $\Vhp$, which holds for $1$ (mass) and for $g\eta'_h$ and $H\uvec_h$ (linear regime), and
only up to a projection defect in the nonlinear regime, whose multipliers $B_h$ and
$\mathbf F_h$ have degree $2p$.

\begin{assumption}[Exactness and flux admissibility]\label{ass:cons}
\mbox{}
\begin{enumerate}[topsep=0pt,itemsep=2pt,label=(\roman*)]
\item All volume and face integrals are evaluated exactly for their polynomial
integrands;
\item the numerical fluxes~\eqref{eq:rusanov} and~\eqref{eq:normal-penalty} and the
trace~\eqref{eq:upwind-trace} are single-valued on each face, and the facewise constants
$\alpha\ge0$ and $\bar\eta_F>0$ take the same value from both sides;
\item $\Omega$ is bi-periodic and the bottom ($b$) is time-independent.
\end{enumerate}
\end{assumption}

\begin{proposition}[Mass conservation]\label{prop:mass}
Under Assumption~\ref{ass:cons}(ii)--(iii), for every $p\ge0$, every polygonal mesh and every
$\beta\ge0$, the semi-discrete scheme~\eqref{eq:dg-weak-eta} is locally conservative and
conserves mass globally, $\tfrac{\dd}{\dd t}\int_{\Omega}\eta_h=0$. 
\end{proposition}

Taking $\phi_h=1\in\Vhp$, the volume term vanishes and the face contributions of two neighboring elements are equal and
opposite, so element mass changes only through the shared numerical flux and the global sum
telescopes on the bi-periodic domain. Because $\int_\Omega\eta_h$ is a linear functional
of the state, the property is inherited exactly by the fully discrete RK4 scheme.

\begin{proposition}[Total absolute vorticity]\label{prop:vorticity}
Under Assumption~\ref{ass:cons}, for every $\gamma\ge0$ the weak curl~\eqref{eq:weakcurl}
satisfies $\int_\Omega\zeta_h=0$ at all times, so the total absolute vorticity
$\int_\Omega(\zeta_h+f)=f|\Omega|$ is conserved exactly.
\end{proposition}

Taking $\phi_h=1$ in~\eqref{eq:weakcurl}, the volume term vanishes, and the single-valued trace
$\uvec_h^{\gamma}$ of~\eqref{eq:upwind-trace} enters each face from the two
neighboring elements with opposite tangents, so the face terms cancel in the sum over $\Th$,
$\sum_{\elem\in\Th}\langle1,\uvec_h^{\gamma}\!\cdot\mathbf t_{\elem}\rangle_{\partial\elem}
=\sum_{F\in\Fh}\int_F\uvec_h^{\gamma}\!\cdot(\mathbf t^{+}+\mathbf t^{-})=0$. Employing, instead, the
element-wise vorticity~\eqref{eq:vort-elementwise}, whose boundary term carries each element's own
trace, would yield $\int_\Omega\zeta_h=\sum_{F\in\Fh}\int_F\jump{\uvec_h}_t$, which
does not vanish in general.

\paragraph{The linear regime.}
The linear system~\eqref{eq:swe-lin} is discretized with the spaces and fluxes
of~\eqref{eq:dg-weak-eta}--\eqref{eq:momentum-flux}, replacing $\mathbf F_h$ by $H\uvec_h$ and
$B_h$ by $g\eta'_h$, with $\bar\eta_F=H$ in the coefficients.

\begin{proposition}[Semi-discrete energy identity, linear RSWE]
\label{prop:linear-energy}
Let $(\eta'_h,\uvec_h)\in\Vhp\times\Vvhp$ solve the polytopal DG discretization
of~\eqref{eq:swe-lin} on the bi-periodic domain, and let
\begin{equation}\label{eq:disc-energy-lin}
E^{\mathrm{lin}}_h(t)=\tfrac12\int_\Omega\!\big(g\,(\eta'_h)^2+H\,|\uvec_h|^2\big)\dd\xvec ,
\qquad \|(\eta'_h,\uvec_h)\|_E:=\big(2E^{\mathrm{lin}}_h\big)^{1/2}.
\end{equation}
Then, under Assumption~\ref{ass:cons}(i)--(ii), for every polynomial degree
$p\ge0$, every polygonal mesh $\Th$, and every stabilization parameter
$\beta\ge0$,
\begin{equation}\label{eq:energy-identity}
\frac{\dd}{\dd t}E^{\mathrm{lin}}_h(t)
= -\sum_{F\in\Fh}\alpha_F\Big(g\,\|\jump{\eta'_h}\|^2_{L^2(F)}
                              +H\,\|\jump{\uvec_h}_n\|^2_{L^2(F)}\Big)\ \le\ 0 ,
\end{equation}
with $\alpha_F\ge0$ the value of $\alpha$ on $F$. In particular the linear semi-discrete
scheme is unconditionally $L^2$-stable, and for
the central flux $\beta=0$ the discrete energy is exactly conserved.
\end{proposition}

\begin{proof}
In the linear regime the fluxes~\eqref{eq:rusanov} and~\eqref{eq:normal-penalty} become
$\widehat{H\uvec_h}=H\avg{\uvec_h}+\alpha_F\jump{\eta'_h}$ and
$\widehat{g\eta'_h}=g\avg{\eta'_h}+\alpha_F\jump{\uvec_h}_n$. Take $\phi_h=\eta'_h$ in the
discrete continuity equation and $\vvec_h=\uvec_h$ in the momentum equation, weigh them by
$g$ and $H$, and add them. The left-hand sides add up to
$\dd E^{\mathrm{lin}}_h/\dd t$, and the Coriolis term contributes $Hf\,\uvec_h^{\perp}\!\cdot\uvec_h=0$
pointwise, for any quadrature rule. On each element the two volume terms combine, by the
divergence theorem, into $gH\int_{\partial\elem}\eta'_h\,\uvec_h\cdot\nvec_{\elem}$. Each interior face
receives this term from both sides, with opposite normals, so by the product rule
$\jump{a\mathbf w}_n=\avg{a}\jump{\mathbf w}_n+\jump{a}\cdot\avg{\mathbf w}$ the volume terms sum to
\[
gH\sum_{F\in\Fh}\int_F\big(\avg{\eta'_h}\jump{\uvec_h}_n+\jump{\eta'_h}\cdot\avg{\uvec_h}\big).
\]
The numerical fluxes are single-valued, so their two contributions to $F$ combine into
\[
-\int_F\big(g\,\widehat{H\uvec_h}\cdot\jump{\eta'_h}+H\,\widehat{g\eta'_h}\,\jump{\uvec_h}_n\big).
\]
Their central parts cancel the sum above term by term, and their penalty parts leave
$-\sum_F\alpha_F\int_F\big(g|\jump{\eta'_h}|^2+H\jump{\uvec_h}_n^2\big)$,
which is~\eqref{eq:energy-identity}.
\end{proof}

As for any DG discretization of a first-order symmetric hyperbolic system,
identity~\eqref{eq:energy-identity} holds for every $\beta\ge0$ on any polygonal mesh, so the choice of $\beta$ is a
matter of accuracy and grid-scale noise control rather than stability.

\paragraph{Nonlinear energy budget}
Throughout the rest of this section, $\Pi_{\elem}:L^2(\elem)\to\Poly^{p}(\elem)$ denotes the
local $L^2$ projection, $\Pi_h$ its broken counterpart, and
\begin{equation}\label{eq:cons-notation}
E_h(t):=\sum_{\elem\in\Th}\int_{\elem}\Big(\tfrac12\eta_h|\uvec_h|^2+\tfrac12 g\eta_h^2+g\eta_h b\Big)\dd\xvec,
\end{equation}
whose variational derivatives with respect to $\eta_h$ and $\uvec_h$ are $B_h$ and $\mathbf F_h$.
Energy arguments must therefore test with the projections $\Pi_{\elem}B_h$ and
$\Pi_{\elem}\mathbf F_h$, as in modal entropy-stable DG formulations~\citep{chan2018discretely},
leaving residuals that involve the local projection errors.

In place of the summation-by-parts machinery of collocated
methods~\citep{ricardo2024conservation,taylor2010compatible}, the arguments use element-wise
integration by parts, exact for polynomials under Assumption~\ref{ass:cons}(i), and the
product rule for jumps,
\begin{equation}\label{eq:dg-sbp}
(\phi,\dive\mathbf w)_{\elem}+(\grad\phi,\mathbf w)_{\elem}=\langle\phi,\mathbf w\cdot\nvec_{\elem}\rangle_{\partial\elem},
\qquad \jump{a\mathbf w}_n=\avg{a}\jump{\mathbf w}_n+\jump{a}\cdot\avg{\mathbf w}.
\end{equation}

Testing~\eqref{eq:dg-weak-mom} with $\vvec_h=\Pi_{\elem}\mathbf F_h$
and~\eqref{eq:dg-weak-eta} with $\phi_h=\Pi_{\elem}B_h$, and summing over $\elem\in\Th$,
gives $\dd E_h/\dd t$ on the left, since $\partial_t\eta_h$ and $\partial_t\uvec_h$ lie in the
discrete spaces, and the energy budget
\begin{equation}\label{eq:energy-budget}
\frac{\dd E_h}{\dd t}=-\sum_{\elem\in\Th}\mathcal R_{\elem}-\sum_{F\in\Fh}\mathcal A_F-\sum_{F\in\Fh}\mathcal P_F
\end{equation}
under Assumption~\ref{ass:cons}, with the rotational, central-flux and penalty contributions
\begin{align*}
\mathcal R_{\elem}&:=\big((\zeta_h+f)\uvec_h^{\perp},\Pi_{\elem}\mathbf F_h\big)_{\elem},\\
\mathcal A_F&:=\int_F\Big(\jump{\Pi_h\mathbf F_h}_n\avg{(I-\Pi_h)B_h}
+\jump{\Pi_hB_h}\cdot\avg{(I-\Pi_h)\mathbf F_h}\Big),\\
\mathcal P_F&:=\int_F\alpha\Big(\frac1g\jump{B_h}\cdot\jump{\Pi_hB_h}
+\frac{1}{\bar\eta_F}\jump{\mathbf F_h}_n\jump{\Pi_h\mathbf F_h}_n\Big).
\end{align*}
The face terms $\mathcal A_F$ come from the mismatch between the averages in the fluxes and those
left by the volume terms.
Since $\dive\Pi_{\elem}\mathbf F_h$
and $\grad\Pi_{\elem}B_h$ lie in $\Poly^{p-1}$, the projection errors are orthogonal to them
and the two volume terms collapse, by~\eqref{eq:dg-sbp}, to the single boundary term
$\langle\Pi_{\elem}B_h,\Pi_{\elem}\mathbf F_h\cdot\nvec_{\elem}\rangle_{\partial\elem}$, so all volume
contributions cancel exactly, for arbitrary polygons and arbitrary $p$. Summing over
elements and applying the product rule of~\eqref{eq:dg-sbp} face by face yields~\eqref{eq:energy-budget}
once~\eqref{eq:rusanov} and~\eqref{eq:normal-penalty} are substituted.
Proposition~\ref{prop:vort-energy} below quantifies $\mathcal R_{\elem}$,
Proposition~\ref{prop:energy} bounds $\mathcal P_F$, and Remark~\ref{rem:projected} gives fluxes for
which $\mathcal A_F$ vanishes.

\begin{proposition}[Work of the rotational term]\label{prop:vort-energy}
For every reconstruction of $\zeta_h$, the rotational contribution $\mathcal R_{\elem}$
of~\eqref{eq:energy-budget} satisfies
\begin{equation}\label{eq:rot-defect}
\mathcal R_{\elem}
=-\big((I-\Pi_{\elem})[(\zeta_h+f)\uvec_h^{\perp}],(I-\Pi_{\elem})\mathbf F_h\big)_{\elem},
\end{equation}
which is bilinear in the local projection errors of $(\zeta_h+f)\uvec_h^{\perp}$ and of
$\mathbf F_h$, so the reconstruction of $\zeta_h$ affects the energy budget only together with
the projection error of $\mathbf F_h$. In particular $\mathcal R_{\elem}=0$ whenever $(\zeta_h+f)\uvec_h^{\perp}\in\Vvhp$.
\end{proposition}
\begin{proof}
Write $\mathbf Q_h=(\zeta_h+f)\uvec_h^{\perp}$, so that
$\mathcal R_\elem=(\mathbf Q_h,\Pi_\elem\mathbf F_h)_\elem$. Pointwise,
$\mathbf Q_h\cdot\mathbf F_h=(\zeta_h+f)\,\eta_h\,\uvec_h^{\perp}\cdot\uvec_h=0$, so
$(\mathbf Q_h,\mathbf F_h)_\elem=0$, and splitting
$\mathbf F_h=\Pi_\elem\mathbf F_h+(I-\Pi_\elem)\mathbf F_h$ gives
$\mathcal R_\elem=-\big(\mathbf Q_h,(I-\Pi_\elem)\mathbf F_h\big)_\elem$. The error
$(I-\Pi_\elem)\mathbf F_h$ is orthogonal to $\Poly^p(\elem)$, in particular to
$\Pi_\elem\mathbf Q_h$, so $\mathbf Q_h$ may be replaced by $(I-\Pi_\elem)\mathbf Q_h$, which
gives~\eqref{eq:rot-defect}. If $\mathbf Q_h\in\Vvhp$, as for the Coriolis term alone, this
error vanishes and so does $\mathcal R_\elem$.
\end{proof}

\begin{proposition}[Energy budget]\label{prop:energy}
Let Assumption~\ref{ass:cons} hold, and let $e_B:=(I-\Pi_h)B_h$ and $\mathbf e_{\mathbf F}:=(I-\Pi_h)\mathbf F_h$
be the projection errors of the Bernoulli function and of the mass flux. With the
energy-conjugate penalties of~\eqref{eq:rusanov} and~\eqref{eq:normal-penalty}, each penalty term
of~\eqref{eq:energy-budget} satisfies $-\mathcal P_F\le\mathcal D_F$, with the defect
\begin{equation}\label{eq:penalty-defect}
\mathcal D_F:=\int_F\frac{\alpha}{4}\Big(\frac1g|\jump{e_B}|^2
+\frac{1}{\bar\eta_F}\jump{\mathbf e_{\mathbf F}}_n^2\Big),
\end{equation}
for every $p\ge0$, every polygonal mesh and every $\alpha\ge0$, with no condition on the local
Froude number. The defect $\mathcal D_F$ vanishes whenever $\Pi_h$ acts as the identity on $B_h$ and
$\mathbf F_h$, in particular for every discrete state at $p=0$ with a piecewise constant $b$.
\end{proposition}
\begin{proof}
Jumps are linear and $\Pi_h$ acts element-wise, so on each face
$\jump{\Pi_hB_h}=\jump{B_h}-\jump{e_B}$ and
$\jump{\Pi_h\mathbf F_h}_n=\jump{\mathbf F_h}_n-\jump{\mathbf e_{\mathbf F}}_n$.
Completing the square gives
$\jump{B_h}\cdot\jump{\Pi_hB_h}=\big|\jump{B_h}-\tfrac12\jump{e_B}\big|^2-\tfrac14|\jump{e_B}|^2$,
and the same identity holds for the mass-flux term, so
\begin{equation}\label{eq:penalty-split}
-\mathcal P_F=-\int_F\alpha\Big(\frac1g\big|\jump{B_h}-\tfrac12\jump{e_B}\big|^2
+\frac{1}{\bar\eta_F}\big(\jump{\mathbf F_h}_n-\tfrac12\jump{\mathbf e_{\mathbf F}}_n\big)^2\Big)
+\mathcal D_F.
\end{equation}
The first term on the right is non-positive since $\alpha\ge0$, $g>0$ and $\bar\eta_F>0$, which
gives $-\mathcal P_F\le\mathcal D_F$.
\end{proof}

Combining~\eqref{eq:energy-budget} with Proposition~\ref{prop:energy} bounds the nonlinear energy
budget by its sign-indefinite contributions and the defect,
\begin{equation}\label{eq:energy-bound}
\frac{\dd E_h}{\dd t}\le-\sum_{\elem\in\Th}\mathcal R_{\elem}-\sum_{F\in\Fh}\mathcal A_F
+\sum_{F\in\Fh}\mathcal D_F,
\end{equation}
where $\mathcal R_{\elem}$ is bilinear and $\mathcal D_F$ quadratic in the projection errors, while
$\mathcal A_F$ is linear in them.

\begin{remark}[Same-variable penalties]\label{rem:same-variable}
The energy-conjugate pairing is what makes~\eqref{eq:penalty-split} a sum of squares. With the
classical same-variable penalties $\alpha\jump{\eta_h}$ and $\alpha\jump{\uvec_h}_n$,
to which~\eqref{eq:rusanov} and~\eqref{eq:normal-penalty} reduce in the linear regime, the analogue
of $\mathcal P_F$ becomes a quadratic form in the jumps
$\jump{\uvec_h}_n$, $\jump{\uvec_h}_t$ and $\jump{\eta_h}$, with a defect
linear rather than quadratic in the projection errors. The depth penalty still pairs against
$\jump{B_h}$, which carries the tangential velocity, while the momentum penalty does not act on
$\jump{\uvec_h}_t$, so this form is indefinite at any Froude number whenever the
mean tangential velocity is nonzero, and such penalties can feed energy into the flow through
the faces.
\end{remark}

\begin{remark}[Projected fluxes]\label{rem:projected}
If the fluxes and penalties are built from the projected states,
\begin{equation}\label{eq:rusanov-proj}
\widehat{\eta\uvec}=\avg{\Pi_h\mathbf F_h}+\frac{\alpha}{g}\jump{\Pi_hB_h},
\qquad
\widehat B=\avg{\Pi_hB_h}+\frac{\alpha}{\bar\eta_F}\jump{\Pi_h\mathbf F_h}_n,
\end{equation}
and the rotational term is assembled in mass-flux form $q_h(\Pi_{\elem}\mathbf F_h)^{\perp}$, with
$q_h$ any discrete potential vorticity, then
\begin{equation}\label{eq:energy-diss-proj}
\frac{\dd E_h}{\dd t}=-\sum_{F\in\Fh}\int_F\alpha\bigg(\frac1g|\jump{\Pi_hB_h}|^2
+\frac{1}{\bar\eta_F}\jump{\Pi_h\mathbf F_h}_n^2\bigg)\ \le\ 0,
\end{equation}
with exact energy conservation for $\alpha=0$. The face terms $\mathcal A_F$
of~\eqref{eq:energy-budget} vanish for the fluxes~\eqref{eq:rusanov-proj}, whose averages are those
left by the volume terms. In $\mathcal P_F$, $\jump{B_h}$ and
$\jump{\mathbf F_h}_n$ become $\jump{\Pi_hB_h}$ and $\jump{\Pi_h\mathbf F_h}_n$,
which gives the right-hand side of~\eqref{eq:energy-diss-proj}. In mass-flux form the integrand
$q_h(\Pi_\elem\mathbf F_h)^{\perp}\cdot\Pi_\elem\mathbf F_h$ vanishes pointwise, so the rotational
contribution vanishes with no projection split, for every reconstruction of $\zeta_h$ and every
quadrature rule.
\end{remark}

For computational efficiency reasons, we use the unprojected fluxes and the velocity-based rotational term, at the cost of
$\mathcal R_{\elem}$, $\mathcal A_F$ and $\mathcal D_F$. The projected fluxes of
Remark~\ref{rem:projected}, standard in modal DG formulations pursuing discrete entropy or energy
conservation~\citep{chan2018discretely}, need three local projections per element and stage, and
the mass-flux form, common in energy--enstrophy-conserving
schemes~\citep{Peixoto2016,ricardo2024conservation,ricardo2024entropy}, also needs the rational
function $q_h=(\zeta_h+f)/\eta_h$, which is not integrated exactly. Collocated entropy-stable
methods~\citep{gassner2016wellbalanced,wintermeyer2017entropy,ricardo2024conservation,montoya2025entropy} remove
the analogous aliasing by two-point flux differencing on a nodal summation-by-parts grid, which
a modal polytopal basis does not provide.

\begin{proposition}[Discrete linear geostrophic balance]\label{prop:geobalance}
Let Assumption~\ref{ass:cons}(i)--(ii) hold, let $\psi_h\in\Vhp$ be $C^0$-conforming
across $\Th$, and set
\begin{equation}\label{eq:disc-balance}
\eta'_h=\tfrac fg\,\psi_h,\qquad \uvec_h=\grad^{\perp}\psi_h .
\end{equation}
For the discretization of the linear system~\eqref{eq:swe-lin} with the spaces and fluxes
of~\eqref{eq:dg-weak-eta}--\eqref{eq:momentum-flux} with $\tau=0$, the
continuity and the momentum equations are exactly balanced, for every $\beta\ge0$.
\end{proposition}
\begin{proof}
In the linear system $B_h=g\eta'_h$ and $\mathbf F_h=H\uvec_h$, so the penalties
of~\eqref{eq:rusanov} and~\eqref{eq:normal-penalty} are $\alpha\jump{\eta'_h}$ and
$\alpha\jump{\uvec_h}_n$. Integrating the volume terms by parts back to the strong form
splits the residual of each equation into a volume part and a face part. The volume parts vanish
on every element, since $\uvec_h=\grad^{\perp}\psi_h=(-\partial_y\psi_h,\partial_x\psi_h)$ gives
$\dive\uvec_h=-\partial_{xy}\psi_h+\partial_{xy}\psi_h=0$, while $f\uvec_h^{\perp}=-f\grad\psi_h$
cancels $g\grad\eta'_h=f\grad\psi_h$. The face parts are the numerical fluxes minus the interior
traces of the physical fluxes, on each face of $\elem$,
\begin{equation}\label{eq:balance-residual}
H\big(\avg{\uvec_h}-\uvec_h|_{\elem}\big)\!\cdot\nvec_{\elem}+\alpha\jump{\eta'_h}\cdot\nvec_{\elem}
\quad\text{and}\quad
\Big(g\big(\avg{\eta'_h}-\eta'_h|_{\elem}\big)+\alpha\jump{\uvec_h}_n\Big)\nvec_{\elem},
\end{equation}
which by $\big(\avg{w}-w|_{\elem}\big)\nvec_{\elem}=-\tfrac12\jump{w}$ and
$\big(\avg{\mathbf w}-\mathbf w|_{\elem}\big)\!\cdot\nvec_{\elem}=-\tfrac12\jump{\mathbf w}_n$ are
combinations of $\jump{\eta'_h}$ and $\jump{\uvec_h}_n$ alone. The jump
$\jump{\eta'_h}=\tfrac fg\jump{\psi_h}$ vanishes because $\psi_h$ is $C^0$-conforming, and
$\jump{\uvec_h}_n$ vanishes because
$\uvec_h\!\cdot\nvec_{\elem}=-\partial\psi_h/\partial\mathbf t_{\elem}$ is the tangential derivative
of the trace of $\psi_h$, which is single-valued on each face, while $\mathbf t^{+}=-\mathbf t^{-}$. Both face parts therefore vanish, and the
state~\eqref{eq:disc-balance} is steady for every $\beta\ge0$.
\end{proof}

\begin{remark}[Non-triviality of the hypothesis]\label{rem:c0-subspace}
The $C^0$-conforming subspace of a broken space $\Vhp$ is usually small on general
polygons, and can make Proposition~\ref{prop:geobalance} vacuous. A dimension count shows
why. Consider a periodic Voronoi mesh with $N_{\mathrm c}$ cells whose vertices each join three
cells, so that it has $3N_{\mathrm c}$ faces and $2N_{\mathrm c}$ vertices. A function of $\Vhp$ has
$N_{\mathrm c} N_p$ coefficients, and continuity across a face, which matches two polynomials of
degree $p$ along it, imposes $p+1$ conditions. At a vertex, continuity across two of the
three faces meeting there implies it across the third, so one condition per vertex is
redundant and at most $N_{\mathrm c}(3p+1)$ conditions are independent. The subspace therefore has
dimension at least $N_{\mathrm c}(N_p-3p-1)=N_{\mathrm c}\,p(p-3)/2$, which guarantees non-constant
functions from $p=4$. Below $p=4$ it may reduce to the constants, as it does on a periodic
mesh of regular hexagons already at $p=1$, and~\eqref{eq:disc-balance} then only recovers
the state at rest.
\end{remark}

The normal penalty is what keeps the balanced states of Proposition~\ref{prop:geobalance}
steady. Like the upwind flux of~\eqref{eq:swe-lin}, it leaves the tangential velocity undamped,
so the tangential jump $\jump{\uvec_h}_t=\jump{\grad\psi_h}_n$, which the $C^0$-conformity of
$\psi_h$ does not control, never enters the residual~\eqref{eq:balance-residual}. The momentum
flux of~\citep{ricardo2024conservation} also
penalizes only the normal mass-flux jump, and attains exact discrete linear geostrophic balance in a
collocated spectral-element setting. For a smooth, non-polynomial streamfunction, such as a $\sin$
or $\cos$ profile, the balance holds up to the jumps $\jump{\eta'_h}$ and $\jump{\uvec_h}_n$
in~\eqref{eq:balance-residual}, which vanish under mesh refinement.

In the nonlinear scheme the state~\eqref{eq:disc-balance} adds the self-advection
$(\uvec_h\!\cdot\grad)\uvec_h$ and face terms driven by the kinetic-energy part of the Bernoulli
jump, $\jump{B_h}=\big(\avg{\uvec_h}\!\cdot\mathbf t^{+}\big)\jump{\uvec_h}_t\,\nvec^{+}$, through the depth
penalty and the central Bernoulli flux. The continuity equation stays balanced up to that
penalty, since $\dive(\eta_h\uvec_h)=\grad\eta_h\!\cdot\grad^{\perp}\psi_h=0$, but the momentum
equation is not balanced in general. In particular, the tangential velocity
$\uvec_h\!\cdot\mathbf t_{\elem}=\partial\psi_h/\partial\nvec_{\elem}$ jumps across faces, so the weak curl, built on a
single-valued trace, gives the element-wise vorticity $\Delta\psi_h$, and hence the
$-\Delta\psi_h\grad\psi_h$ part of the self-advection, only when $\jump{\grad\psi_h}_n=0$.
The balance is therefore exact for the linear scheme only, which in the terminology
of~\citep{chertock2018wellbalanced} makes the scheme \emph{linearly} well balanced.

\begin{remark}[Lake at rest]\label{rem:lake}
With bottom topography represented in $\Vhp$, the scheme preserves the lake at rest for every
$\beta\ge0$. At rest, $\uvec_h=\mathbf 0$ and $\eta_h+b=H$, so $B_h=gH$ is constant and
$\mathbf F_h=\mathbf 0$. The Bernoulli volume term then cancels its central face term
by~\eqref{eq:dg-sbp}, the mass-flux terms vanish with $\mathbf F_h$, and the penalties
of~\eqref{eq:rusanov} and~\eqref{eq:normal-penalty} vanish since $\jump{B_h}=\mathbf 0$ and
$\jump{\mathbf F_h}_n=0$. A same-variable depth penalty $\alpha\jump{\eta_h}=-\alpha\jump{b}$
would instead have to be replaced by $\alpha\jump{\eta_h+b}$. With $b\in\Vhp$ the scheme is
unchanged if the free-surface height $\eta_h+b$ is taken as the prognostic variable and the depth
is diagnosed from it, as in~\citep{tumolo2013semi}, since adding $b$ maps $\Vhp$ onto itself. That
formulation preserves the lake at rest also for a general bottom evaluated exactly at the
quadrature points, but then its mass flux may not be polynomial and
Assumption~\ref{ass:cons}(i) may no longer hold. Positivity of $\eta_h$ is not
guaranteed, which does not matter in the deep-water regime of global barotropic models considered
here.
\end{remark}

\paragraph{Vorticity.}

Linearized about a uniform flow $\uvec_0$, dropping the unbalanced term $f\uvec_0^{\perp}$, the
upwind correction of~\eqref{eq:upwind-trace} contributes
\[
-\tfrac{\gamma}{2}H\sum_{F\in\Fh}\int_F\jump{\uvec_h}_t
\big((\uvec_0\!\cdot\nvec^{\mathrm{up}})\jump{\uvec_h}_t-(\uvec_0\!\cdot\mathbf t^{\mathrm{up}})\jump{\uvec_h}_n\big)
\]
to the rate of change of the energy~\eqref{eq:disc-energy-lin}, where $\nvec^{\mathrm{up}}$ and
$\mathbf t^{\mathrm{up}}$ are the outward normal and tangent of the upwind element of $F$, so that
$\uvec_0\!\cdot\nvec^{\mathrm{up}}=|\uvec_0\!\cdot\nvec^{\pm}|$. The first part,
$-\tfrac{\gamma}{2}H\sum_{F}\int_F|\uvec_0\!\cdot\nvec^{\pm}|\,\jump{\uvec_h}_t^2$, damps
the tangential jump at a rate set by the flow across each face, while the second, of either sign,
couples it to the normal jump. In the nonlinear energy budget the upwind correction enters only
through $\mathcal R_{\elem}$ (Proposition~\ref{prop:vort-energy}).

\paragraph{Potential vorticity.}
Apart from the affine Casimirs, mass ($\Phi=1$) and total absolute vorticity ($\Phi(q)=q$),
which are conserved exactly, neither the potential-vorticity Casimirs $\mathcal C_{\Phi}$ nor
the potential enstrophy $\mathcal Z$ of~\eqref{eq:invariants} are conserved. Mimetic C-grid and
finite-element schemes also diagnose the potential vorticity, but on the dual grid or in a
continuous space, where the scheme implies a discrete potential-vorticity equation in flux
form~\citep{Thuburn2009,Ringler2010}, and a suitable potential-vorticity flux then conserves
potential enstrophy~\citep{arakawa1981potential,Bonaventura2005,mcrae2014energy}. The present
scheme diagnoses $q_h=(\zeta_h+f)/\eta_h$ from fields of the same broken space and, as
in~\citep{ricardo2024conservation}, implies no such equation, and therefore no analogue of the
Casimir-preserving constructions~\citep{salmon2004poisson}.

\paragraph{General energy estimates.}
An unconditional energy estimate for the nonlinear scheme remains open, since it is not
established whether $\mathcal R_\elem$, $\mathcal A_F$ and $\mathcal D_F$
in~\eqref{eq:energy-bound} can be absorbed by the face dissipation, and the nonlinear regime is therefore assessed
empirically in Section~\ref{sec:experiments}.

\section{Software implementation}
\label{sec:software}
In this section we introduce the computational framework, which is based on the \VULPES library \citep{antonietti_et_al_vulpes}.
\subsection{\texorpdfstring{\VULPES library}{Vulpes library}}
\label{sec:exp-vulpes}
The method is implemented in \VULPES \citep{antonietti_et_al_vulpes}, a novel C\texttt{++} polytopal DG
library\footnote{\url{https://vulpeslib.github.io}} whose weak forms, for scalar and
vector-valued problems, are written in a symbolic expression framework that mirrors their
mathematical notation, and the shallow-water solver used here is one such instantiation. The
expressions are specialized at compile time for the spatial dimension, the finite element space
and the integrand; element-local dense algebra uses Eigen~\citep{eigenweb}, and distributed
vectors and matrices are PETSc objects~\citep{petsc-user-ref}. Integrals over polygonal cells use
sub-triangulation or quadrature-free reduction to the cell boundary, selected per weak form as in
Section~\ref{sec:quadfree}, and the nonlinear residual is never assembled into a global matrix,
since each element and face contribution is accumulated directly into the stage vector. The
alternative formulations of Section~\ref{sec:polydg} (the full Cartesian and the same-variable
penalties, the choices of $\alpha$ and both vorticity reconstructions) are run-time options.
Distributed-memory runs partition the mesh once, at set-up. The periodic Voronoi
file of Section~\ref{sec:exp-voronoi} is read on rank zero; its dual graph is
partitioned by PT-Scotch~\citep{chevalier2008ptscotch} through its ParMETIS interface, and every rank receives its own cells together with one
layer of ghost cells. The two-sided face
quantities, such as the local wave speeds of~\eqref{eq:hll}, read neighbor values from a ghost-padded local copy of the
state, refreshed once per Runge--Kutta stage, so the state is communicated once
per stage rather than once per partition-boundary face.

\subsection{VoronoiMeshes.jl}
\label{sec:exp-voronoi}
Voronoi meshes are generated externally using
VoronoiMeshes.jl\footnote{\url{https://github.com/CGFD-USP/VoronoiMeshes.jl}}
and read into \VULPES \citep{antonietti_et_al_vulpes} as \texttt{.vtu} files. VoronoiMeshes.jl is a Julia
package that builds bi-periodic planar Voronoi
tessellations by Lloyd relaxation of an initial generator set to a
centroidal Voronoi tessellation (CVT)~\citep{DuFaberGunzburger1999}.
Lloyd's algorithm repeatedly relocates each generator to the centroid of
its own Voronoi cell, iterating to a prescribed tolerance. Local
resolution variation uses a prescribed density field instead of a uniform
one, as in regionally refined SCVT meshes~\citep{Ju2011,Ringler2013,Santos2021}.

\begin{figure}
\centering
\includegraphics[width=\linewidth]{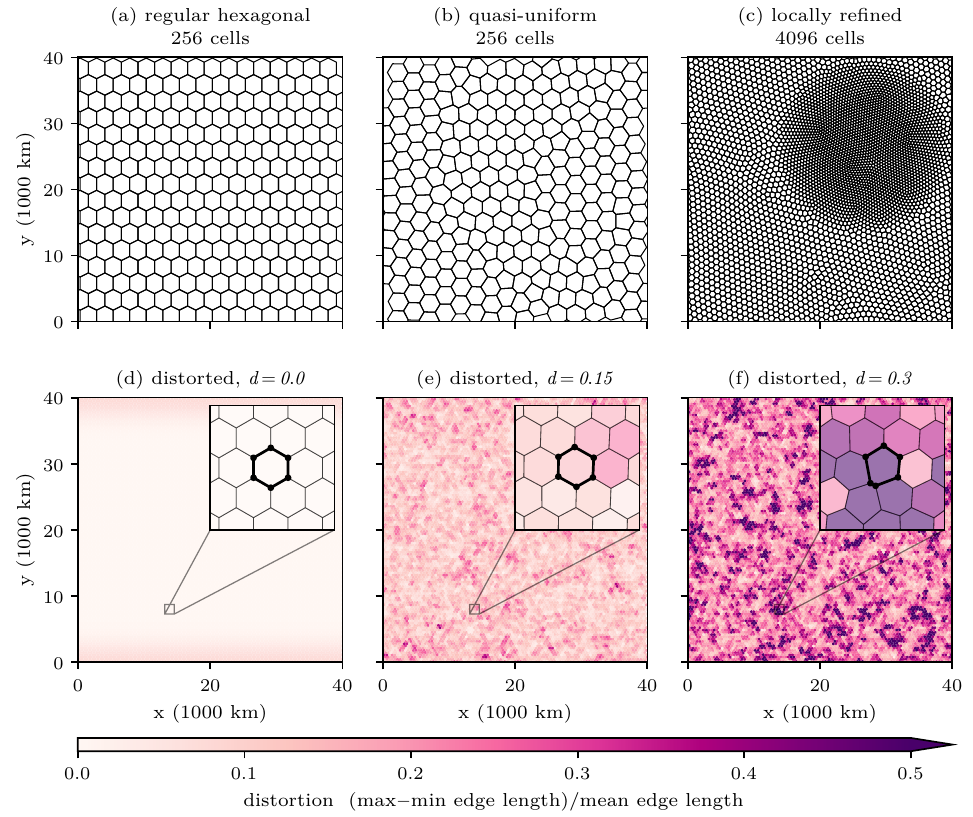}
\caption{Representative meshes from each considered family, shown at low
resolution for visibility. (a)--(c): regular hexagonal, quasi-uniform, and
locally refined Voronoi meshes. (d)--(f): distorted Voronoi mesh at three
points along the $d$-sweep, colored by the per-cell distortion metric
(max$-$min edge length, normalized by the mean edge length). The insets zoom on the same region in each panel, with the cell edges drawn,
centered on a cell (outlined, vertices marked) that is highly distorted at $d=0.3$.}
\label{fig:mesh-gallery}
\end{figure}

\begin{figure}
\centering
\includegraphics[width=\linewidth]{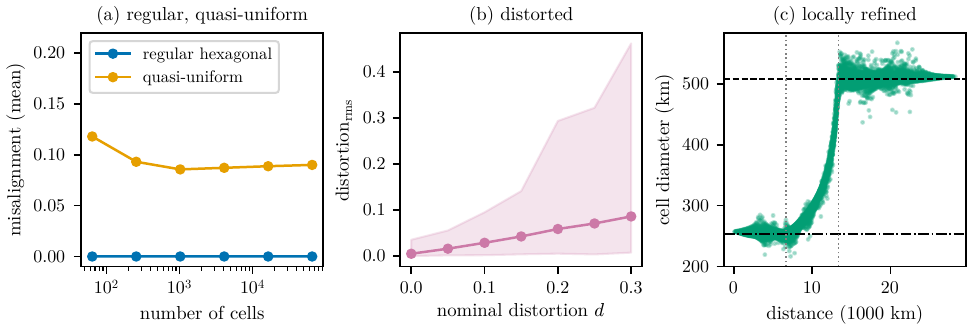}
\caption{Quantitative characterization of the mesh families.
(a)~Mean cell misalignment~\citep{Peixoto2013}: the normalized asymmetry
between opposite edges of an even-sided cell, zero when every cell's
opposite edges are equal and parallel.
(b)~Achieved distortion: the root-mean-square deviation of the edge lengths
about their quadratic mean (normalized), versus the nominal distortion
parameter $d$, mean with min--max band, for the distorted Voronoi mesh.
(c)~Cell diameter versus distance from the refinement center for the
locally refined Voronoi mesh (16384 cells), with the median diameters of the
background (dashed) and of the core (dash-dotted), and the edges of the
refined region and of its transition band (dotted).}
\label{fig:mesh-diagnostics}
\end{figure}

\paragraph{Mesh families.}
Four families of bi-periodic Voronoi tessellations are used, three of them
centroidal, generated on the unit square and rescaled to $\Omega=(0,L)^2$
(Section~\ref{sec:exp-setup})\footnote{\url{https://users.ime.usp.br/~pedrosp/meshes/2027-polyDGpaper/}}.
\begin{itemize}
  \item \emph{regular hexagonal meshes}:
  a sequence of 6 levels ranging from 64 to 65536 cells
  ($\hmax\approx6255\to196$~km) with near-regular hexagons. The hexagons
  are not perfectly regular since a tessellation of a doubly periodic
  \emph{square} does not have the required $\sqrt3$ aspect ratio. Every
  cell is therefore a congruent, slightly elongated hexagon, preserving
  opposite edges equal and parallel. See Figure~\ref{fig:mesh-gallery}a.

  \item \emph{quasi-uniform Voronoi meshes}:
  the same six resolution levels, but with each level initialized from a
  random set of points. The relaxation converges to mostly hexagonal
  tessellations with pentagon--heptagon pairs, matching the irregularity of
  quasi-uniform spherical meshes. See Figures~\ref{fig:mesh-gallery}b
  and~\ref{fig:mesh-diagnostics}a.

  \item \emph{locally refined Voronoi meshes}:
  the same six resolution levels, relaxed under a circular density field
  (expected double resolution in the inner region). The density field is
  constant inside a disc of radius $L/6$ centered at $(2/3,2/3)$ of the
  domain, constant outside radius $L/3$, and linearly interpolated in
  between. See Figures~\ref{fig:mesh-gallery}c
  and~\ref{fig:mesh-diagnostics}c.

  \item \emph{distorted Voronoi meshes}:
  a fixed-resolution set of meshes (11600 cells, $\hmax\approx462$~km, between levels 3 and 4
  of the refinement families)
  where each CVT generator is displaced by an independent Gaussian
  perturbation (standard deviation $d\cdot d_c$, clamped to $\pm0.3d_c$,
  where $d_c=\sqrt{|\Omega|/N_{\mathrm c}}$, with $N_{\mathrm c}$ the number of cells, is the characteristic generator
  spacing) at nominal distortions
  $d\in\{0,0.05,\dots,0.30\}$, followed by 10 fixed Lloyd iterations.
  Figures~\ref{fig:mesh-gallery}d--f and~\ref{fig:mesh-diagnostics}b show
  the increasing distortion as $d$ grows.
\end{itemize}

All four families satisfy Assumption~\ref{ass:regularity}, since at every resolution each cell
has an inradius $\varrho_\elem\ge0.3\,\hK$, and the triangles joining the center of the
inscribed disc to the faces then give $|T_\elem^F|/|F|\ge\varrho_\elem/2\ge0.15\,\hK$.

\emph{Distortion} is the per-cell edge-length range normalized by the mean edge length, and its
root-mean-square counterpart is the deviation of the edge lengths about their quadratic mean,
normalized by that mean.

\emph{Misalignment}~\citep{Peixoto2013} is the normalized asymmetry
between opposite edges of an even-sided cell. It is exactly zero at every resolution for the
regular family, whose $\sqrt3$ stretch preserves the reflection symmetry of the honeycomb, and
positive for the quasi-uniform family (Figure~\ref{fig:mesh-diagnostics}a). In the distorted
family a few cells are always far more distorted than the family average, and the worst cell
degrades as $d$ grows (Figure~\ref{fig:mesh-diagnostics}b).

\section{Numerical experiments}
\label{sec:experiments}

This section assesses the method of Section~\ref{sec:polydg} on the mesh
families of Section~\ref{sec:exp-voronoi}, in order of increasing complexity.
Section~\ref{sec:exp-setup} fixes the configuration and the diagnostics.
Section~\ref{sec:exp-linear} treats the linear regime, where the exact
solutions are closed-form and the results of Section~\ref{sec:conservation}
hold without projection defects, so that the discretization is tested before
any nonlinear effect is added. The nonlinear steady states follow under
refinement and under controlled distortion at fixed resolution, and are also compared with the TRSK
finite-volume scheme (Section~\ref{sec:exp-steady}). The unsteady regime is then explored with the unstable jet, through the
choice of $\beta$, the effect of resolution and degree, the invariants and spectra, and local
refinement (Section~\ref{sec:exp-jet}), and the section closes with
the computational efficiency and parallel scalability of the implementation
(Section~\ref{sec:exp-scaling}). Grid imprinting is therefore
measured on the steady states and on an unsteady flow, since it is the
property the method is meant to improve.
Every experiment uses the normal penalty with the upwind weak curl, and runs with the full
Cartesian penalty scheme are quoted only where they motivate this choice
(Sections~\ref{sec:exp-linear} and~\ref{sec:exp-jet}).

\subsection{Setup and diagnostics}
\label{sec:exp-setup}

All experiments use the Earth-scale configuration $\Omega=(0,L)^2$ with
$L=2\pi R_E$, $R_E=6371.22$~km, a flat bottom $b\equiv0$, $g=9.80616$~m/s$^2$, reference depth $H=10^4$~m (gravity-wave
speed $c=\sqrt{gH}\approx313$~m/s), and $f=2\Omega_E$ with
$\Omega_E=7.292\times10^{-5}$~s$^{-1}$, except for the stationary vortex,
which carries its own Coriolis parameter, given below with the benchmarks.
The scheme is the normal penalty~\eqref{eq:normal-penalty} with the
energy-conjugate depth flux~\eqref{eq:rusanov}, the local HLL coefficient~\eqref{eq:hll} and the upwind weak
curl~\eqref{eq:weakcurl} with $\gamma=1$, although the theory of
Section~\ref{sec:conservation} keeps $\gamma$ general. The stabilization parameter is
$\beta=0.5$ in every experiment except the comparisons over $\beta$ in the linear regime
(Section~\ref{sec:exp-linear}) and the sweep of Section~\ref{sec:exp-jet}, which justifies that
value. Polynomial degrees
$p=1,\dots,4$ are run throughout. Time integration uses RK4 with
$C_{\mathrm{CFL}}=0.4$ in~\eqref{eq:cfl}.
The three refinement families (regular hexagonal, quasi-uniform and locally
refined) span six levels, from 64 to 65536 cells, and the distorted family has
the fixed resolution of 11600 cells with nominal distortions
$d=0,0.05,\dots,0.30$ (Section~\ref{sec:exp-voronoi}). Convergence rates are
therefore measured on the refinement families and sensitivity to cell
irregularity on the distorted set, at a resolution held fixed so that the two
effects are not confounded.

\paragraph{Diagnostics.}
Against an exact solution, the depth error $e_\eta=\eta_h-\eta$ splits into the evolution error
$\varepsilon_\eta=\eta_h-\Pi_h\eta$ and the projection error $\Pi_h\eta-\eta$, which are orthogonal
in $L^2$, so that $\|e_\eta\|^2=\|\varepsilon_\eta\|^2+\|\Pi_h\eta-\eta\|^2$. The projection error is
the error of the best approximation of the exact solution in $\Vhp$ and does not depend on the
scheme. The evolution error vanishes at $t=0$, since the initial state is $\Pi_h\eta(0)$, and
measures what the scheme adds during the run. Errors are reported as the relative depth error
$\|e_\eta\|/\|\eta'(0)\|$, i.e.~the root-mean-square over $\Omega$ of $e_\eta$ divided by that of the
initial depth perturbation $\eta'=\eta-H$. It is dimensionless, comparable between benchmarks
and, in the linear regime, independent of the wave amplitude. The relative velocity error
$\|e_{\mathbf{u}}\|/\|\mathbf{u}(0)\|$ is defined in the same way from the velocity vector. Observed convergence orders are averaged over the three finest
level-to-level steps of each family, so that the pre-asymptotic coarse levels do not enter the
rate.
The invariants~\eqref{eq:invariants} are exported at fixed intervals during
time integration. Mass is monitored through the relative drift of
$\int_{\Omega}\eta_h$, which Proposition~\ref{prop:mass} conserves exactly.
Energy is reported as the drift of the \emph{available} energy
\begin{equation}\label{eq:available-energy}
E_h'=\int_{\Omega}\tfrac12\,\eta_h|\uvec_h|^2\dd\xvec
+\tfrac12 g\bigg(\int_{\Omega}\eta_h^2\dd\xvec
-\frac{1}{|\Omega|}\Big(\int_{\Omega}\eta_h\dd\xvec\Big)^{2}\bigg),
\end{equation}
which removes from~\eqref{eq:invariants} the potential energy of the state of
rest carrying the same mass, a constant by Proposition~\ref{prop:mass} that
holds no dynamics and would otherwise dominate the diagnostic. Potential
enstrophy is reported as in~\eqref{eq:invariants}, and total absolute
vorticity through the drift of $\int_{\Omega}(\zeta_h+f)$, which the weak
curl~\eqref{eq:weakcurl} conserves exactly whereas the element-wise
reconstruction~\eqref{eq:vort-elementwise} does not
(Proposition~\ref{prop:vorticity}).

\paragraph{Kinetic-energy spectra.}
Spectra are computed from the exported velocity field as the shell-averaged
kinetic energy per unit mass, $\tfrac12|\uvec_h|^2$, with the definition used
for the same benchmarks in~\citep{peixoto2019semi}. The discontinuous field is
sampled on the exporter's own sub-triangulation of each cell, at eight samples
per cell width, interpolated onto a uniform periodic grid, and the squared
Fourier amplitudes are summed over annular shells $[n,n+1)$ of the wavenumber magnitude.

\paragraph{Benchmarks.}We next list the considered benchmarks:
\begin{itemize}
  \item \emph{Linear regime}: the plane wave with rotation (a linear geostrophic
  adjustment), the inertia--gravity (Poincar\'e) wave and a geostrophically balanced state,
  all exact solutions of the linear system~\eqref{eq:swe-lin}, defined with
  their parameters and regime in Section~\ref{sec:exp-linear}. Used there to
  verify the theory of Section~\ref{sec:conservation} against the code and,
  at small amplitude, to cross-check the linear and the nonlinear code paths.

  \item \emph{Zonal geostrophic balance} of~\citep{peixoto2019semi}: the
  zonal flow $u=u_0\sin(2\pi y/L)$, $v=0$, with $u_0=50$~m/s, and the depth
  $\eta=H+\tfrac{fu_0L}{2\pi g}\cos(2\pi y/L)$ in geostrophic balance with it
  (the depth varies by $\pm4738$~m around its mean $H$, Rossby number
  $2\pi u_0/(fL)=0.05$, Froude number $u_0/c=0.16$). Since $u$ depends only on $y$ and $v=0$, the advection term
  vanishes and the balance is an exact steady solution of the nonlinear
  RSWE~\eqref{eq:swe-vecinv}. It is not representable in $\Vhp$, so its
  projection evolves slightly and the error after one day of integration
  measures the discretization. Its streamlines are straight and parallel to
  the $x$-direction.

  \item \emph{Stationary vortex}: a radially symmetric exact steady state centered at
  $(L/2,L/2)$ in gradient-wind balance, $f\,u_{\theta}+u_{\theta}^2/r=g\,\mathrm{d}\eta/\mathrm{d}r$
  \citep{chertock2018wellbalanced}. The depth is the compactly supported bump
  $\eta=H-D\cos^{8}(\pi r/(2r_0))$ for $r<r_0$ and $\eta=H$ beyond, and the
  azimuthal velocity follows from the balance in closed form,
  $u_{\theta}=\tfrac{r}{2}\big(-f+\sqrt{f^2+(4g/r)\,\mathrm{d}\eta/\mathrm{d}r}\,\big)$,
  so the state is smooth ($u_{\theta}\in C^6$) and exactly periodic. Unlike
  the zonal balance, its flow crosses the faces of a polygonal mesh at every
  angle. It uses its own Coriolis parameter
  $f=2c/L=1.5645\times10^{-5}$~s$^{-1}$, so that the domain is two deformation
  radii wide, and $D$ and $r_0$ are set so that the maximum wind
  $U=31.3$~m/s is reached at $R=0.1\,L$ ($D=417$~m, $r_0=0.379\,L$). This
  matches the dimensionless numbers of the strong setting
  of~\citep{kurganov2022wellbalanced} (Rossby number $0.5$, Froude number
  $0.1$, Burger number $25$), with a smooth profile in place of their
  piecewise-linear one, and its centrifugal term accounts for $31\%$ of the
  depression. Integrated for 10 days, enough for gravity waves to cross the
  domain about seven times and for the vortex to complete one rotation at
  its radius of maximum wind.

  \item \emph{Barotropically unstable jet} of~\citep{peixoto2019semi}, the
  planar analogue of the test of~\citep{Galewsky2004}: two narrow zonal jets
  of opposite direction, $u=u_0\sin^{81}(2\pi y/L)$ with $u_0=50$~m/s,
  centered at $y=L/4$ and $y=3L/4$ with a width at half maximum of about
  1660~km, and the depth in geostrophic balance with them, obtained by
  numerical integration in $y$ from $\eta=H$ at $y=0$. Each jet is perturbed
  by the Gaussian depth bump $0.01\,H\,e^{-(r/r_b)^2}$, where
  $r_b=L/\sqrt{1000}\approx1270$~km and $r$ is the distance to a point on the
  jet axis, $(0.85\,L,0.75\,L)$ on one jet and $(0.15\,L,0.25\,L)$ on the
  other, so that the initial state is symmetric under a rotation by
  $180^\circ$ about the center of the domain. The balanced jets are
  barotropically unstable, and the perturbation triggers their roll-up into
  trains of vortices after six to eight days, with a transfer of energy to
  small scales. Integrated for 20 days, through the roll-up and the turbulent
  vortex street that follows, on the quasi-uniform and locally refined meshes.
\end{itemize}

\paragraph{Reference finite-volume scheme.}
The TRSK scheme~\citep{Thuburn2009,Ringler2010}, the C-grid finite-volume
discretization used in MPAS, is the reference low-order method on Voronoi
grids. It carries the depth at the cell generators and the velocity component normal to each
Voronoi edge, at the midpoint of the Delaunay edge that crosses that Voronoi edge. Its
sensitivity to grid irregularity was analyzed in~\citep{Peixoto2016}, which proposed a
consistent variant that
reconstructs the tangential velocity and the kinetic energy from the cell velocity
of~\citep{Perot2006} and interpolates the depth to the vertices barycentrically. The variant is tested here with the TRSK positions of the variables, to allow for a direct comparison.
Both schemes run in the Julia package
VoronoiShallowWater.jl\footnote{\url{https://github.com/CGFD-USP/VoronoiShallowWater.jl}} on
the same bi-periodic meshes, with RK4 and the time step $0.14\,\min_e d_e/(c+100~\mathrm{m/s})$,
where $d_e$ is the length of the Delaunay edge $e$, small enough that the time error is
negligible. Their errors are measured as in~\citep{Peixoto2016}, from the values of the depth at
the cell generators and of the normal velocity at the edge points, with root-mean-square norms
weighted by the cell areas and by the areas associated with the edges and normalized as above. On a given mesh, TRSK carries about four
unknowns per cell (one depth and about three normal velocities, since a cell has about six
edges, each shared with a neighbor) against $3N_p$ for PolyDG, from 9 at $p=1$ to 45 at $p=4$. At equal numbers
of unknowns TRSK would therefore run on a mesh with about $3N_p/4$ times more cells, i.e. with
$\hmax$ smaller by a factor between 1.5 ($p=1$) and 3.4 ($p=4$).
Initial states and exact solutions are projected onto $\Vhp$ with quadrature
exact to degree $2p+3$, and the error norms are evaluated with quadrature
exact to degree $2p+7$, which keeps the quadrature error far below the
discretization error at every resolution used.

\subsection{Linear regime}
\label{sec:exp-linear}

The linear system~\eqref{eq:swe-lin} is discretized with the same spaces,
numerical fluxes and time integrator as the nonlinear one and is run as a
separate equation set. In this regime $B_h=g\eta_h$ and $\mathbf F_h=H\uvec_h$
belong to the discrete spaces, so the projection defects of
Section~\ref{sec:conservation} are absent and
Propositions~\ref{prop:linear-energy} and~\ref{prop:geobalance} apply as
stated. All linear runs use the quasi-uniform family at levels 0 to 4 (64 to
16384 cells) with $C_{\mathrm{CFL}}=0.1$, a reduced Courant number that keeps
the spatial error dominant even at $p=4$. At a fixed Courant number the RK4
error decreases like $\Delta t^4\propto\hmax^4$ and would otherwise cap the
observed order of $p=4$ near 4.

\paragraph{Test cases.}
The two wave tests use the wavenumber $k=2\pi n/L$ with $n=3$ wavelengths
across the domain in each direction. At this scale, the rotational and the
gravitational terms of the dispersion relation $\omega^2=f^2+gHk^2$ carry
almost equal weight ($gHk^2/\omega^2=0.51$, $\omega=1.42f$), whereas for $n=1$
the frequency would lie within 6\,\% of the inertial one and the tests would
mostly probe the Coriolis term.
\begin{itemize}
  \item \emph{Plane wave with rotation}, a geostrophic-adjustment problem.
  The fluid starts at rest with the depth perturbation
  $\eta'=\eta-H=A\,(\sin kx+\sin ky)$, $A=1$~m, which is not balanced. The
  exact solution splits into a steady geostrophic part, carrying the fraction
  $f^2/\omega^2=0.49$ of the depth amplitude, and a standing inertia--gravity
  oscillation carrying the rest. Integrated for
  $T=L/c\approx1.5$ days, or 4.2 wave periods.

  \item \emph{Poincar\'e wave}, a pure fast mode made of two inertia--gravity
  waves with velocity amplitude
  $U_0=1$~m/s and the consistent depth amplitude $U_0Hk/\omega\approx22.7$~m.
  Integrated over one period, $2\pi/\omega\approx8.4$~h, after which the
  exact solution returns to the initial state, so its error measures the
  phase and amplitude errors of the discrete wave.

  \item \emph{Geostrophic balance}, a sinusoidal streamfunction at $n=1$ with
  velocity amplitude 1~m/s and the depth, of amplitude
  $fL/(2\pi g)\approx95$~m, in geostrophic balance with it. A steady state
  of~\eqref{eq:swe-lin} that $\Vhp$ cannot represent exactly, held for one
  day.
\end{itemize}

\begin{figure}
\centering
\includegraphics[width=\linewidth]{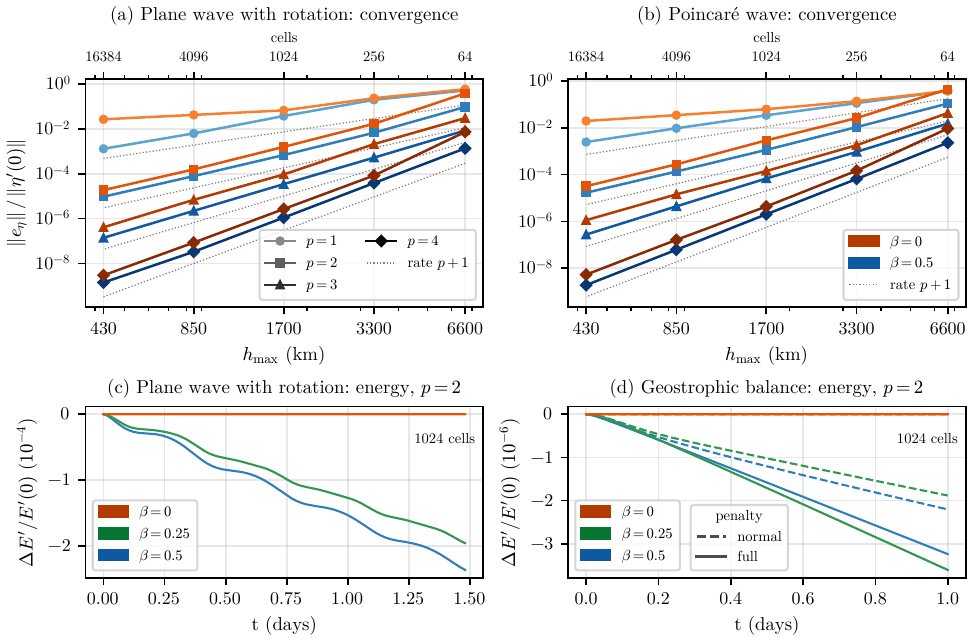}
\caption{Linear regime on the quasi-uniform family, wave number $n=3$,
$C_{\mathrm{CFL}}=0.1$. Panels (a) and (b) show the relative depth error
$\|e_\eta\|/\|\eta'(0)\|$ (RMS) against the mesh resolution $\hmax$, for the
plane wave with rotation after $T=L/c$ (a) and the Poincar\'e wave after one
period (b). Dotted lines show the rate $\hmax^{p+1}$. Panels (c) and (d) show
the relative change of the available energy at $p=2$ on 1024 cells, for the
plane wave at amplitude 1000~m (c) and for the geostrophic balance under the
full Cartesian (solid) and the normal (dashed) penalty (d). In (a) and (b) the shade of each
color darkens with $p$. The $\beta=0$ curves of (c) and (d) lie on zero at this scale.}
\label{fig:linear-regime}
\end{figure}

\paragraph{Convergence.}
With $\beta=0.5$ the depth error of both waves decreases at the formal rate
(Figure~\ref{fig:linear-regime}(a,b)), and the observed orders from the three finest
levels are 2.4, 3.2, 4.0 and 5.0 for the plane wave and 1.9, 3.2, 4.0 and 5.1
for the Poincar\'e wave, for $p=1$ to 4. Without penalty ($\beta=0$, the
central flux) the errors are 2 to 4 times larger for $p\ge2$. At $p=1$ they
are 8 to 21 times larger and converge at order 1 only, the suboptimal rate of
the central flux for odd degrees~\citep{hesthaven2007nodal}. The penalty
therefore improves accuracy already in the linear regime, besides controlling
grid-scale noise in the nonlinear one. The velocity error of the Poincar\'e wave also decreases
at the formal rate, whereas that of the plane wave decreases at about $p+\tfrac12$ for $p\le3$
and levels off near $1.6\times10^{-9}$~m/s at $p=4$. A likely cause is the steady geostrophic
part of the plane wave, whose tangential velocity jump the linear equations neither damp nor
propagate.

\paragraph{Energy conservation.}
Figure~\ref{fig:linear-regime}(c) tests Proposition~\ref{prop:linear-energy}
on the plane wave at $p=2$ on 1024 cells, with the amplitude
$A=1000$~m, showing that
at $\beta=0$ it gives exact conservation of the discrete
energy~\eqref{eq:disc-energy-lin}, the rotational contribution canceling
pointwise, and the available part of the energy
changes by only $3.5\times10^{-10}$ over the run (residual dissipation of
RK4 at this time step).
For $\beta>0$ the proposition gives a non-increasing energy, and the energy
decreases steadily, by $2\times10^{-4}$, without increasing between any two
outputs.
At $p=4$ (not shown) both statements hold, with changes of $2\times10^{-11}$
at $\beta=0$ and $1\times10^{-9}$ at $\beta>0$, a dissipation five orders of
magnitude smaller than at $p=2$, because the penalty acts on the face jumps,
which shrink with the approximation error.

\paragraph{Geostrophic balance.}
The normal penalty preserves discrete geostrophic states built from a continuous
streamfunction exactly (Proposition~\ref{prop:geobalance}), whereas the full Cartesian
penalty ($\tau=1$) also damps their tangential velocity jump. The balanced state of the
benchmark is not exactly representable in $\Vhp$, so its projection is balanced only up to
the projection error, and both penalties dissipate part of its energy
(Figure~\ref{fig:linear-regime}(d), $p=2$, 1024 cells). The full Cartesian penalty
dissipates 1.5 to 1.9 times more over the day, $3.2$ to $3.6\times10^{-6}$ against $1.9$ to
$2.2\times10^{-6}$ at $\beta=0.25$ and $0.5$. At $p=4$ the projection error is small enough
that neither penalty removes a measurable amount of energy (below $2\times10^{-11}$), and at
both orders the depth error after one day agrees between the two penalties to within
10\,\%. The advantage of the normal penalty is therefore small in the linear regime.

\paragraph{Small-amplitude limit of the nonlinear solver.}
Finally, the nonlinear solver is compared with the linear exact solution on
the plane wave with rotation at amplitudes $A=1$, 10 and 100~m, on 16384
cells. The terms neglected in~\eqref{eq:swe-lin} are quadratic, so the two
should differ by $O(A^2)$, and the difference grows with exponent 2.00 in $A$
at $p=2$, 3 and 4, while at $p=1$ the discretization error dominates at
$A=1$~m. The
nonlinear solver therefore reduces to the linear one in the small-amplitude
limit.

\subsection{Nonlinear steady states: accuracy, convergence and robustness}
\label{sec:exp-steady}

Both nonlinear benchmarks of Section~\ref{sec:exp-setup} are exact steady
states of~\eqref{eq:swe-vecinv}, so the error after a fixed integration time
is entirely numerical. The zonal balance is aligned with the domain and has $v\equiv0$, whereas
the vortex crosses faces at every angle and carries a centrifugal term half
the size of the Coriolis one (Rossby number $0.5$). Each state is run on the
regular, quasi-uniform and locally refined families at all six levels, from
64 to 65536 cells, for $p=1,\dots,4$ at $\beta=0.5$, the zonal balance for one
day and the vortex for 10 days. Both states change little in time, so the RK4 error stays below
the spatial error at $C_{\mathrm{CFL}}=0.4$.

\begin{figure}
\centering
\includegraphics[width=\linewidth]{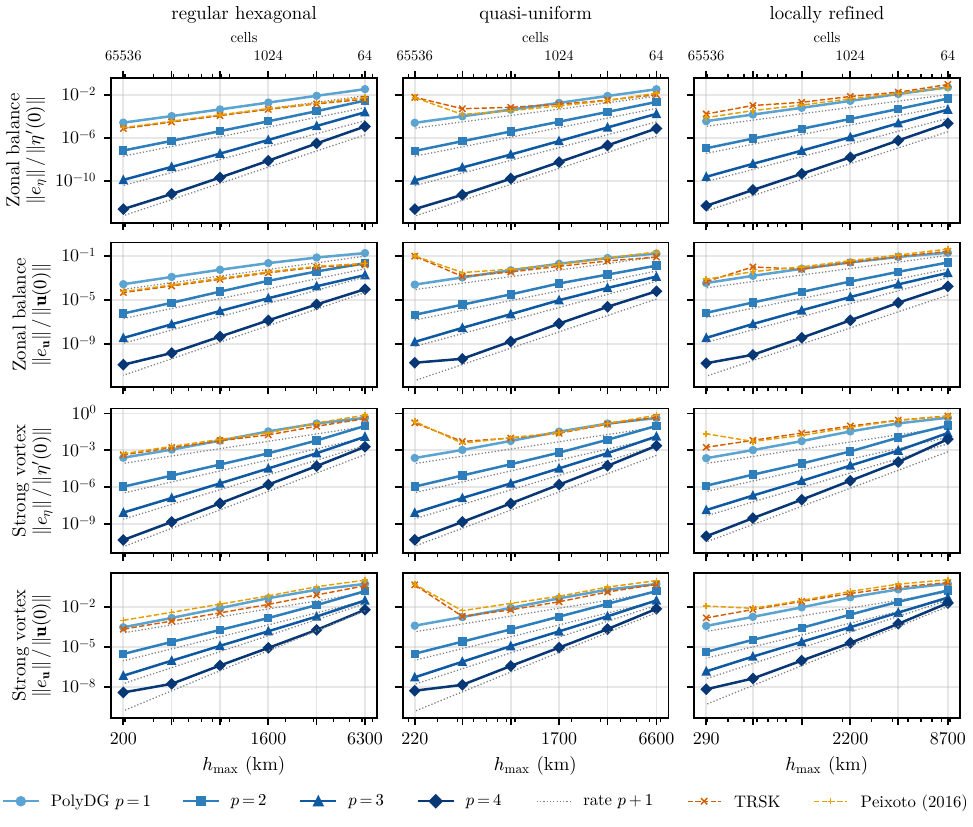}
\caption{Convergence of the nonlinear steady states, relative depth error
$\|e_\eta\|/\|\eta'(0)\|$ and relative velocity error
$\|e_{\mathbf{u}}\|/\|\mathbf{u}(0)\|$ (RMS) against the mesh resolution $\hmax$, for the
zonal geostrophic balance after one day (first two rows) and the strong stationary
vortex after 10 days (last two rows), on the regular hexagonal, quasi-uniform and
locally refined families, $\beta=0.5$. Dotted lines show the rate
$\hmax^{p+1}$, and shade and marker give $p$ (light $p=1$ to dark $p=4$). Dashed lines show the
TRSK scheme~\citep{Ringler2010} and its consistent variant~\citep{Peixoto2016}
on the same meshes, with the errors of the depth at the cell generators and of the
normal velocity at the edge points~\citep{Peixoto2016}.}
\label{fig:convergence}
\end{figure}

\paragraph{Convergence.}
The depth error of the zonal balance decreases at the formal rate on all three families up to
65536 cells (Figure~\ref{fig:convergence}), with orders 2.1, 3.0, 4.1 and 5.0
on the regular hexagonal family for $p=1$ to 4
and within 0.1 of these on the quasi-uniform one, and at $p=4$ its error reaches
about $2\times10^{-13}$ of the perturbation on both, close to roundoff, which lowers the last
step to 4.6 and 4.7. On the locally
refined family, whose resolution is measured by the size of its coarsest cells, the error
decreases at the same rates, 3.1 at $p=2$ and 5.1 at $p=4$, and its level-to-level
rates stay at $p+1$ up to the finest level, above the rate $p+\tfrac12$ that error
estimates for upwind discontinuous Galerkin methods guarantee for linear advection on general
meshes~\citep{johnson1986analysis,peterson1991note}. The error decays at the same rate
in the refined region, the transition band and the coarse background (not shown), except on
the last step at $p=4$, where the error in the refined region and the band reaches roundoff. 

The depth error of the strong vortex decreases at the formal rate as well
(Figure~\ref{fig:convergence}), with orders 2.3, 3.1, 4.1 and 5.0 for $p=1$ to 4 on the
quasi-uniform family from 16384 to 65536 cells, within 0.2 of these on the other two families,
and its level-to-level rates settle at $p+1$ on all three families.

The velocity error of both states decreases close to the formal rate $p+1$ for $p\le3$
(Figure~\ref{fig:convergence}). At $p=4$ it decreases at about order 5 up to 16384 cells, but
its rate drops below 4 on the last step to 65536 cells, while the depth error keeps an order
of about 5 on that step. This drop comes from roundoff in the gradient of the Bernoulli
function, which stays close to $gH$. The roundoff accumulates in the velocity jumps that the
normal penalty does not damp and, at this resolution and degree, exceeds the truncation error of
the velocity, as verified with a lake at rest (not shown).

The depth-error rates agree across the three families, from the regular hexagons
to the irregular cells of the quasi-uniform family and of the transition band of the locally
refined one, so the scheme is robust to cell irregularity. For the finite-volume schemes on
Voronoi meshes of modern weather and climate models, such as
TRSK~\citep{Thuburn2009,Ringler2010,Skamarock2012}, the cell geometry is known to lower the
convergence order of the discrete operators and to imprint itself on the
error~\citep{Peixoto2013,Peixoto2016}, and the two finite-volume schemes run here show it
(Figure~\ref{fig:convergence}). On the regular hexagons their errors decrease at second order and
are below those of PolyDG at $p=1$ for the zonal balance and of similar size for the vortex. On
the quasi-uniform family their order drops, to about one for the depth error of the zonal balance
with TRSK, and on both irregular families the finite-volume errors exceed those of PolyDG at
$p=1$, by up to almost an order of magnitude with TRSK. The finest quasi-uniform mesh has 43 slightly
obtuse Delaunay triangles, which the finite-volume schemes handle poorly, so that their errors
increase on the last refinement step, whereas the PolyDG depth error keeps decreasing at the
formal rate there. The order of the PolyDG error does not
depend on the cell shape, so the scheme avoids the grid imprinting of these low-order methods.

\begin{figure}
\centering
\includegraphics[width=\linewidth]{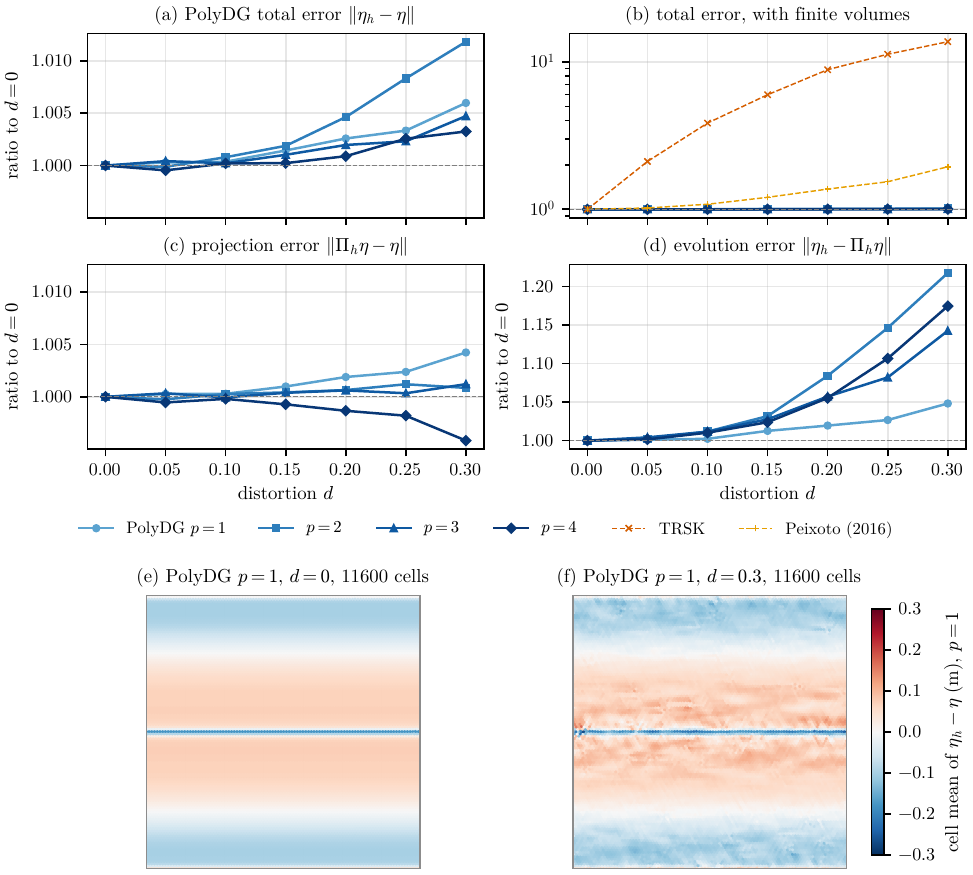}
\caption{Zonal geostrophic balance on the distorted meshes at 11600 cells after one day,
$\beta=0.5$. (a) RMS of the PolyDG total error $\eta_h-\eta$ against the distortion $d$,
relative to the undistorted mesh ($d=0$), with shade and marker giving $p$ (light $p=1$ to dark
$p=4$), and (b) the same with the TRSK scheme and its consistent variant (dashed) on a
logarithmic axis. (c) Projection error $\Pi_h\eta-\eta$ and (d) evolution error
$\eta_h-\Pi_h\eta$, as in (a). (e), (f) Cell mean of the total error at $p=1$ on the undistorted
(e) and the most distorted (f) mesh.}
\label{fig:distortion}
\end{figure}

\paragraph{Distortion.}
The zonal balance is also run on the distorted set, whose resolution is fixed at 11600 cells
while the cell geometry is degraded gradually from $d=0$ to $d=0.30$
(Figure~\ref{fig:mesh-gallery}(d)--(f)), for $p=1,\dots,4$ at $\beta=0.5$. The total error
barely depends on the distortion, growing by about 1\,\% at most at $d=0.30$ for every order
(Figure~\ref{fig:distortion}(a)). It is dominated by the projection error, which barely changes
with $d$ (Figure~\ref{fig:distortion}(c)), while the evolution error, a small part of the total,
grows with $d$ (Figure~\ref{fig:distortion}(d)). At $p=1$ the cell means of the total error form
zonal bands that follow the structure of the flow, on the undistorted as on the most distorted
mesh (Figure~\ref{fig:distortion}(e,f)), so the error pattern is not dominated by
the cell distortion of Figure~\ref{fig:mesh-gallery}(f). The finite-volume schemes are far more sensitive
(Figure~\ref{fig:distortion}(b)). From $d=0$ to $d=0.30$ the depth error of
TRSK grows by more than an order of magnitude, and that of its consistent variant nearly doubles.
On the undistorted mesh the TRSK error is below that of PolyDG at $p=1$, and on the most
distorted one it is well above it.

\begin{figure}
\centering
\includegraphics{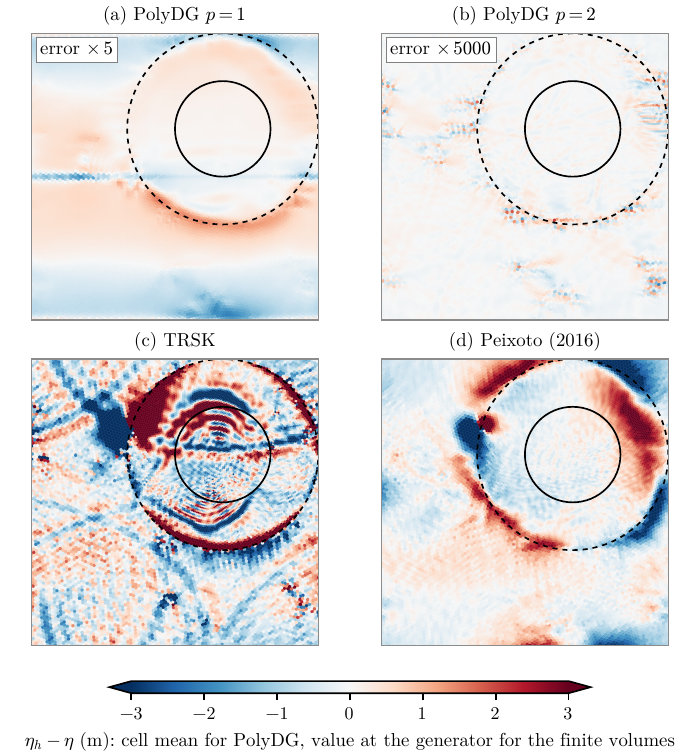}
\caption{Total depth error $\eta_h-\eta$ of the zonal geostrophic balance after one day on the
locally refined mesh with 16384 cells, as the cell mean for PolyDG ($\beta=0.5$) at (a) $p=1$
and (b) $p=2$, multiplied by 5 and 5000 respectively, and as the value at the cell generators
for (c) the TRSK scheme~\citep{Ringler2010} and (d) its consistent variant~\citep{Peixoto2016}, on
one color scale that the finite-volume errors exceed in part of the domain. Circles mark the
refined region (solid) and the outer edge of its transition band (dashed).}
\label{fig:refined-fields}
\end{figure}

\paragraph{Local refinement.}
On the locally refined mesh, which varies both the cell size and the cell shape
(Figure~\ref{fig:mesh-gallery}(c)), the error should be smaller in the refined region than in
the coarse background, with no mark of the transition between the two. At $p=1$ the PolyDG error
follows the flow, in zonal bands as on the distorted set, and at $p=1$ and $p=2$ the cell mean
errors are several times smaller in the refined region than in the background and no larger in
the transition band (Figure~\ref{fig:refined-fields}(a,b)). The finite-volume errors are instead
concentrated where the mesh changes. With TRSK the error has a similar magnitude in the refined
region and in the background and is about twice as large in the transition band
(Figure~\ref{fig:refined-fields}(c)). The consistent variant reduces the error in the refined
region, but its error is largest in the transition band, in dipoles along it
(Figure~\ref{fig:refined-fields}(d)). As under distortion, the PolyDG error is set by the flow and
the finite-volume errors by the mesh.

\clearpage
\subsection{Unstable jet: stabilization, resolution and local refinement}
\label{sec:exp-jet}

\begin{figure}
\centering
\includegraphics[width=\linewidth]{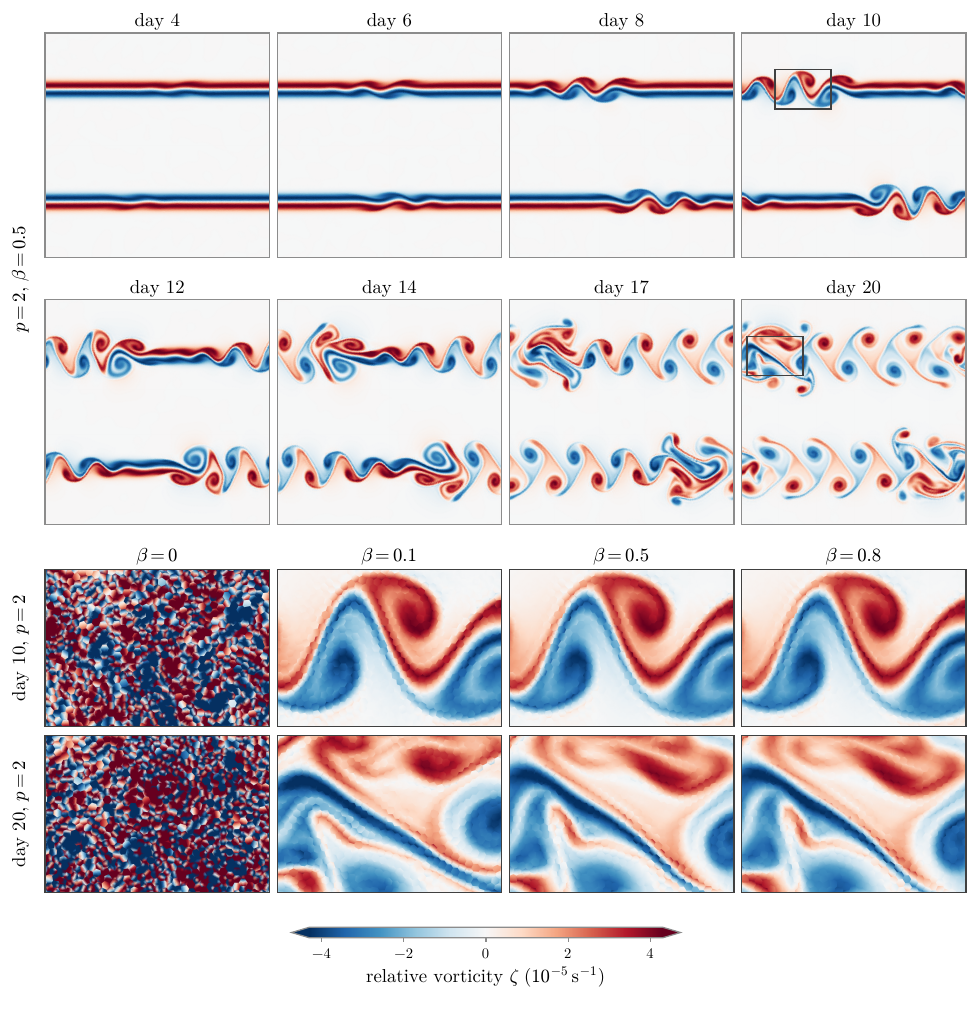}
\caption{Relative vorticity $\zeta_h$ of the unstable jet on the quasi-uniform
mesh at 16384 cells. First two rows: the whole domain from day 4 to day 20 for
$p=2$ and $\beta=0.5$, with rectangles on the day-10 and day-20 panels marking
the zoom windows. Last two rows: those windows at days 10 and 20 for
$\beta=0$, 0.1, 0.5 and 0.8, on a common color scale that the run at $\beta=0$
saturates.}
\label{fig:jet-vorticity}
\end{figure}

The unstable jet is integrated for 20 days on the quasi-uniform mesh with
16384 cells, for $p=1,\dots,4$ and $\beta=0$, 0.1, 0.2, 0.5 and 0.8. At $\beta=0.5$
both jets stay zonal up to day 6 and develop waves near the perturbations by day 8. They have
rolled up into vortices by day 10, the vortex train covers both jets by day 14, and by day 20 it
has become a street of vortices with no grid-scale noise (Figure~\ref{fig:jet-vorticity}, first
two rows, $p=2$).

\begin{figure}
\centering
\includegraphics[width=\linewidth]{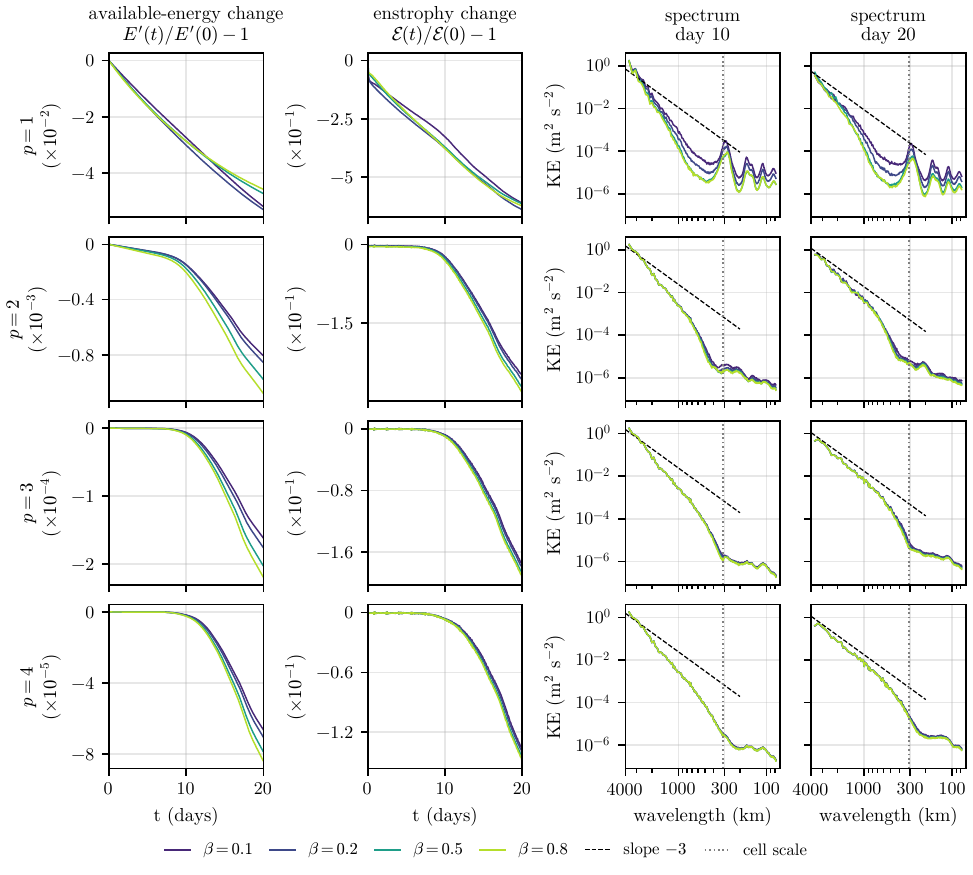}
\caption{Invariants and spectra of the unstable jet over 20 days on the
quasi-uniform mesh at 16384 cells, for $p=1$ to 4 (rows) and $\beta=0.1$, 0.2, 0.5
and 0.8 (colors, dark to light). First column: available-energy change
$E_h'(t)/E_h'(0)-1$. Second column: enstrophy change
$\mathcal E(t)/\mathcal E(0)-1$. The power of ten of each of these axes is given in its label,
and it differs between rows. Last two columns: kinetic-energy spectrum (m$^2$\,s$^{-2}$) at days
10 and 20 at wavelengths below 4000~km, with a $k^{-3}$ reference (dashed) and the mean cell
size (dotted).}
\label{fig:jet-budget}
\end{figure}

\paragraph{Choice of $\beta$.}
Section~\ref{sec:conservation} leaves $\beta$ free, since the linear scheme is
stable for every $\beta\ge0$ (Proposition~\ref{prop:linear-energy}), but the
nonlinear scheme needs a penalty. Without it ($\beta=0$) the jet diverges within the
first day at $p=1$, 3 and 4. At $p=2$ it completes the 20 days, but grid-scale noise
fills the domain from the first day (Figure~\ref{fig:jet-vorticity}, last two rows), the
enstrophy grows by more than an order of magnitude and the available energy grows as well,
which the sign-indefinite $\mathcal R_\elem$ and $\mathcal A_F$ allow when no penalty acts. Any
$\beta\ge0.1$ removes the noise at every order, the energy then decreases between consecutive
hourly outputs, and from $\beta=0.1$ to 0.8 the vortices are the same at day 10 and differ only
in detail by day 20. The invariants and the spectra change little across this range
(Figure~\ref{fig:jet-budget}), the energy loss growing only moderately with $\beta$. The
scheme therefore needs a penalty but not a tuned one, and $\beta=0.5$, used
in all other experiments, lies inside the range where the results barely depend on it.

\paragraph{Full Cartesian penalty scheme.}
The same jet was also run with the full Cartesian penalty scheme of
Section~\ref{sec:formulation}, $\tau=1$ with the element-wise vorticity (not shown).
This scheme keeps the flow free of grid-scale noise only above a threshold between
$\beta=0.3$ and 0.4, the noise dominating the flow at $\beta=0.2$, and at $\beta=0.5$ it
dissipates about twice as much energy by day 20 and smooths the finest filaments. These runs motivate the
normal penalty with the upwind weak curl.

\begin{figure}
\centering
\includegraphics[width=\linewidth]{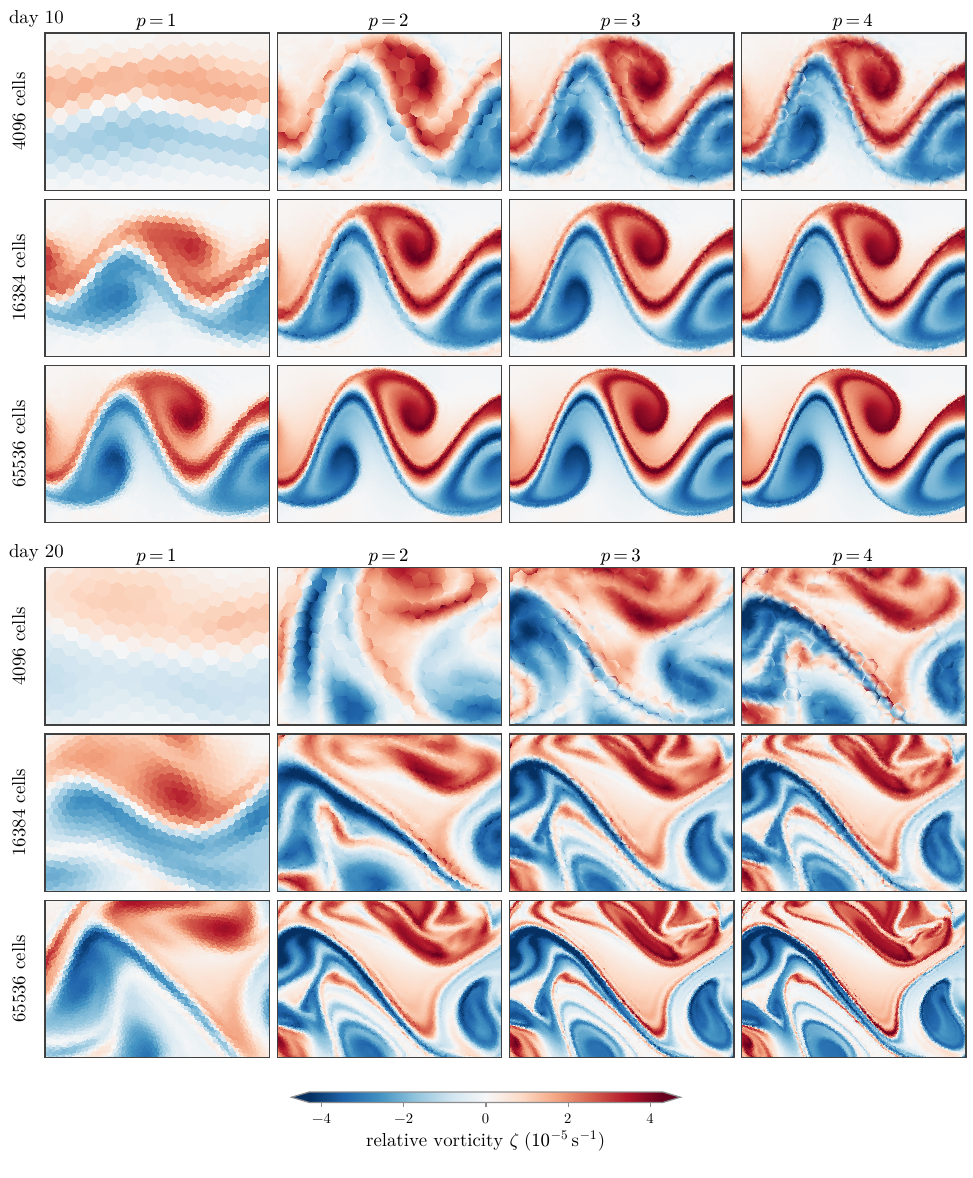}
\caption{Relative vorticity $\zeta_h$ of the unstable jet at days 10 (top) and 20 (bottom),
$\beta=0.5$, on the quasi-uniform family at 4096, 16384 and 65536 cells (rows), for $p=1$ to
4 (columns), in the zoom windows of Figure~\ref{fig:jet-vorticity} and on its color scale.}
\label{fig:jet-resolution}
\end{figure}

\paragraph{Resolution and degree.}
At day 10 the roll-up is the same for every $p\ge2$ from 16384 cells on, with the vortices in
the same places and only the filaments sharpening with resolution and degree
(Figure~\ref{fig:jet-resolution}, top). At 4096 cells $p=3$ and 4 already reach this state,
whereas the cells remain visible at $p=2$ and the jets do not roll up at $p=1$. At $p=1$ the
jets only meander at 16384 cells and roll up at 65536 cells. At a similar number of unknowns
the higher degree is far more accurate. With 10 coefficients per cell and field, $p=3$ at 4096
cells forms the vortices that $p=1$ at 16384 cells, with 3, misses, and $p=2$ at 16384 cells
resolves the filaments better than $p=1$ at 65536 cells with half the unknowns. By day 20 the
flow has become turbulent and the vortex streets of different runs differ in detail, but the
best-resolved runs, $p\ge3$ at 16384 cells and $p\ge2$ at 65536 cells, keep the same large
vortices, with filaments that thin as the resolution and the degree increase
(Figure~\ref{fig:jet-resolution}, bottom). At 4096 cells the cells remain visible at $p=2$, and
$p=4$ shows cell-scale ripples along the strongest filaments.

\paragraph{Invariants.}
Mass is conserved to roundoff (Proposition~\ref{prop:mass}).
In every run with $\beta>0$ the available energy~\eqref{eq:available-energy} decreases
monotonically between consecutive hourly outputs, consistent with Proposition~\ref{prop:energy},
which makes the penalty dissipative up to the defect $\mathcal D_F$. At $\beta=0.5$ the energy
lost by day 10 is about 3\,\% of the initial value at $p=1$ and two to four orders of
magnitude smaller at $p\ge2$ (Figure~\ref{fig:jet-budget}, first column), and at $p\ge3$
nearly all of it is lost after day 5, once the roll-up feeds the small scales whose face jumps
the penalty damps. The enstrophy $\mathcal E=\tfrac12\int_\Omega\zeta_h^2$ loses about a third
of its initial value by day 10 at $p=1$ and at most 3\,\% at $p\ge2$ (second column), while
the potential enstrophy, dominated by the planetary part $f^2/\eta$, changes by at most
0.2\,\%. The weak curl conserves $\int_\Omega\zeta_h$ to roundoff in every run, as
Proposition~\ref{prop:vorticity} predicts.

\paragraph{Spectra.}
The kinetic-energy spectra approach the $k^{-3}$ slope of the enstrophy cascade of
shallow-water turbulence~\citep{polvani1994coherent} as the roll-up turns the jets
into a turbulent vortex street (Figure~\ref{fig:jet-budget}, last two columns). At
day 10 they are still steeper than $k^{-3}$ and fall off sharply at wavelengths below
about 940~km, three times the mean cell size of 313~km. By day 20 the cascade has filled the
intermediate scales, and the slope over 1000--4000~km is about $-4$ at $p=2$, $-3.6$ at $p=3$ and
$-3.4$ at $p=4$, close to $k^{-3}$ only at the highest degrees. At $p=1$ the scheme dissipates the
enstrophy before it reaches these scales, and the spectra stay about as steep as at
day 10. The spectra are computed after interpolating the discontinuous field onto a uniform grid,
so the peak at the cell scale at $p=1$ and $p=2$ most likely reflects the inter-element jumps rather
than the flow.

\begin{figure}
\centering
\includegraphics[width=\linewidth]{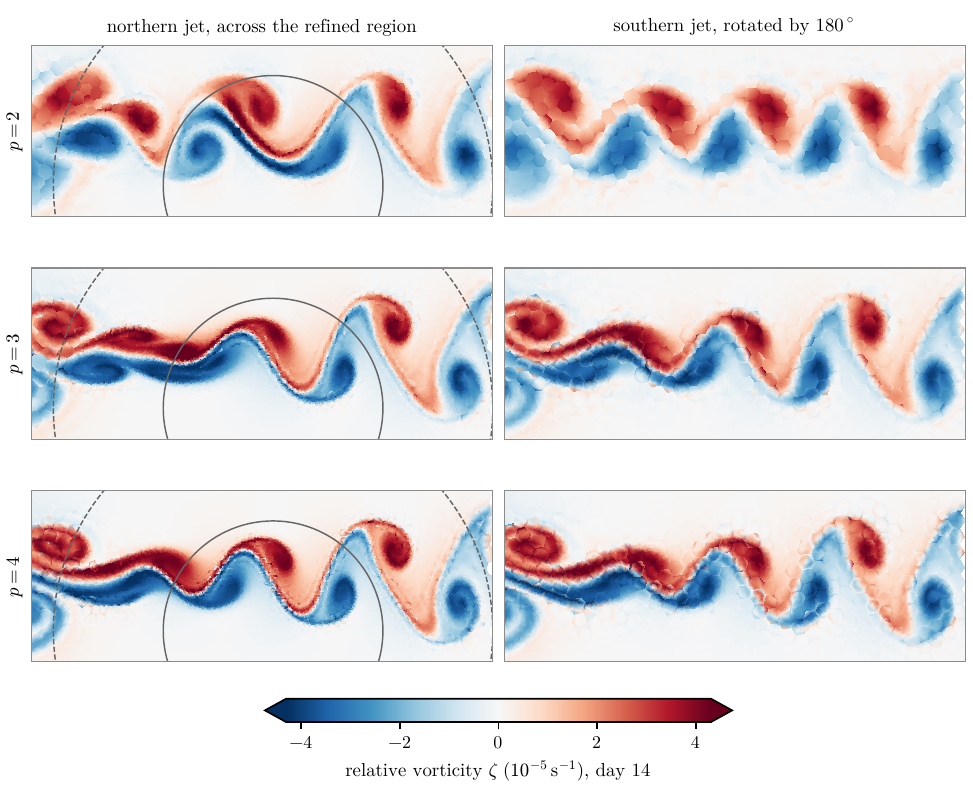}
\caption{Relative vorticity $\zeta_h$ of the unstable jet on the locally
refined mesh at 4096 cells, $\beta=0.5$, day 14, for $p=2$, 3 and 4 (rows). Left: the northern jet
across the refined region, $12\le x\le40$ and $24.8\le y\le35.2$ (1000~km). Right: the southern jet
rotated by $180^\circ$, the image of the northern jet under the symmetry of the initial condition.
Gray circles mark the refined region (solid) and the outer edge of its transition band (dashed).
At $p=2$ the southern jet shows clearly the background cells.
}
\label{fig:jet-refined}
\end{figure}

\paragraph{Local refinement.}
On the locally refined family the northern branch of the jet crosses the refined region at
$y=3L/4$, while the southern one, the image of the northern branch under the symmetry of the
initial condition, stays in the background. At 4096 cells and day 14 the northern vortices,
inside the refined region, carry thinner filaments than the southern ones. The southern vortices
show the background cells and, at $p=2$, lag behind in their roll-up, and no feature marks the
transition band (Figure~\ref{fig:jet-refined}). With 16384 cells the two vortex trains differ
only in detail. As for the zonal balance (Section~\ref{sec:exp-steady}), local refinement
therefore resolves finer scales where the cells are small, without imprinting the change of
cell size on the solution.

\FloatBarrier
\subsection{Computational efficiency and scalability}
\label{sec:exp-scaling}

All runs reported in this section were performed with the MPI parallelization
of Section~\ref{sec:exp-vulpes} on the NEMESIS and KAMI clusters of the
Department of Mathematics, Politecnico di Milano. NEMESIS is a single server with
two 84-core AMD EPYC 9634 processors (168 cores) and 1.5~TB of memory; KAMI has 40
nodes, each with two 24-core AMD EPYC 7413 processors (48 cores, 96 hardware
threads) and 512~GB of memory. The parallel performance is measured on KAMI, with
one MPI rank per physical core and one thread per rank. The nodes are linked by
25~Gb/s Ethernet, without InfiniBand or RDMA, so MPI messages between nodes
travel over TCP, with a latency about 200 times higher and a bandwidth about 25
times lower than between two ranks of one node. Since $\mathsf{M}$ is block-diagonal, the mass
solve needs no communication. In each stage a rank exchanges data only with the
ranks that own its ghost cells, once to refresh the state in the ghost cells and
once to send the face contributions computed for ghost cells back to their
owners, and each time step adds one global reduction. 

Each run integrates the
zonal balance on the quasi-uniform family with the same number of RK4 steps at
every core count of a series, 12 for strong and 40 for weak scaling. The time
per step excludes the set-up, the output and the first step, which also stores
per-cell tables of the sub-triangulation and of the basis values for the later
steps, and each point is the median of three runs. Strong scaling keeps the mesh
of 65536 cells fixed (1.2, 2.0 and 2.9 million degrees of freedom at $p=2$, 3
and 4) and increases the number of cores from one up to 10 nodes (480 cores).
Weak scaling starts from one core and holds 256 or 1024 cells per core while the
mesh grows by a factor of 4 per level, up to 65536 cells on 256 cores (8 nodes)
and on 64 cores (2 nodes), with 32 ranks per node when a run spans several
nodes.

\begin{figure}
\centering
\includegraphics[width=\linewidth]{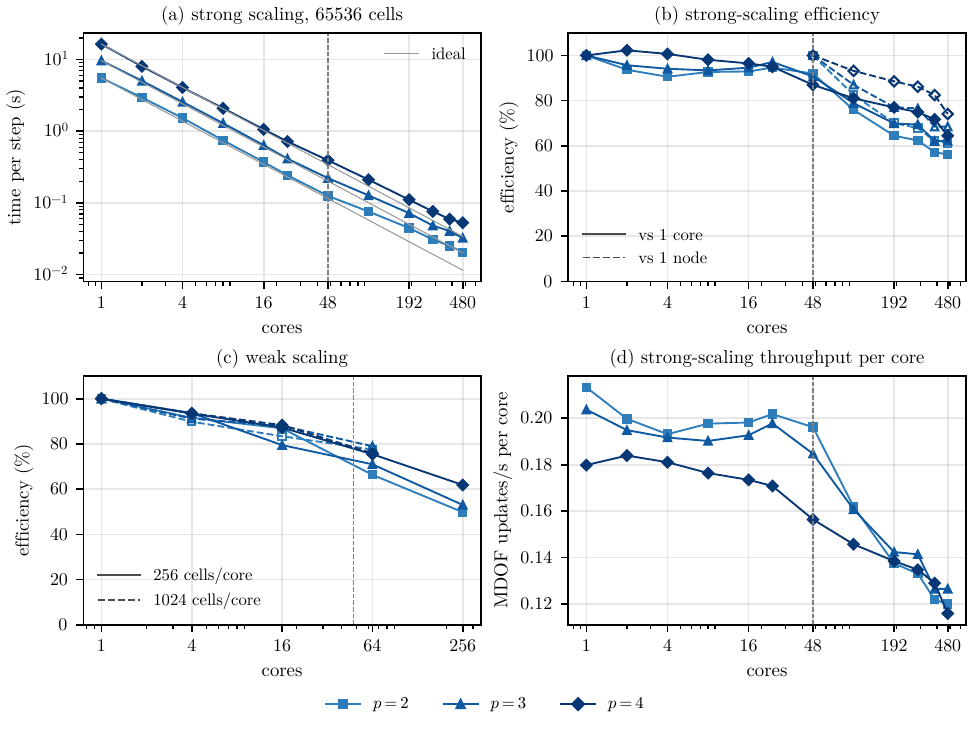}
\caption{Parallel scaling on the zonal geostrophic balance, quasi-uniform family, one MPI rank
per core on nodes of 48 cores, medians of three runs. (a) Strong scaling at 65536 cells,
wall-clock time per time step $T(n)$ on $n$ cores for $p=2$, 3 and 4, with the ideal time $T(1)/n$
(gray). (b) Strong-scaling efficiency relative to one core, $T(1)/(n\,T(n))$, and to one node,
$48\,T(48)/(n\,T(n))$. (c) Weak scaling from one core at 256 and 1024 cells per core, efficiency
as the time per step on one core over that on $n$ cores, with 32 ranks per node on more than one
node. (d) Degrees of freedom updated per second and core in the strong scaling, $N/(n\,T(n))$
for $N$ degrees of freedom. The vertical dashed lines mark one node.}
\label{fig:scaling}
\end{figure}

Within one node the implementation scales close to ideal, with a parallel
efficiency of 87--92\% at 48 cores relative to one core for all three degrees
(Figure~\ref{fig:scaling}a and b), and one core updates 0.21, 0.20 and 0.18
million degrees of freedom per second at $p=2$, 3 and 4
(Figure~\ref{fig:scaling}d). Beyond one node the efficiency decreases, since
part of each time step goes to the communication between nodes, while the
speed-up still grows up to 480 cores. Relative to one node the efficiency at
480 cores, where each rank holds about 140 cells, is 61, 69 and 74\%. Weak scaling confirms the source of this loss
(Figure~\ref{fig:scaling}c), since on 64 cores of 2 nodes the efficiency is
76--79\% at 1024 cells per core and 66--75\% at 256 cells per core, where the
communication takes a larger share of the step, and it falls to 50--62\% on 256
cores of 8 nodes. The higher degrees scale better across nodes, because the work
per step grows faster with $p$ than the communication time.

\FloatBarrier
\section{Conclusions}
\label{sec:conclusions}

This work shows that, on irregular Voronoi meshes like those of weather and climate models, a
polytopal discontinuous Galerkin discretization of the rotating shallow water equations can be
high-order accurate while mimicking physical properties of the continuous model. The scheme, in vector-invariant form, uses
energy-conjugate face penalties scaled by a local HLL coefficient, penalizes only the normal
component of the mass-flux jump in the momentum equation, and reconstructs the vorticity by an
upwind weak curl. On any polygonal mesh and for every polynomial approximation degree, it conserves mass and
total absolute vorticity exactly. The linearized scheme satisfies an exact energy identity, which
makes it stable for every penalty parameter $\beta\ge0$, and keeps discrete geostrophic balance
exactly. In the nonlinear energy budget the penalty terms are dissipative up to a defect quadratic
in the projection errors, with no condition on the local Froude number
(Proposition~\ref{prop:energy} and~\eqref{eq:energy-bound}). With bottom topography represented
in the discrete space, the formulation also preserves the lake at rest.

The exact balance, the conservation of total absolute vorticity and the nonlinear energy bound
rest on how the scheme treats the velocity jump across faces. The full Cartesian penalty, which
penalizes the whole velocity jump as componentwise Rusanov and HLL fluxes do, also damps the
tangential jump that a geostrophically balanced velocity carries across faces, and so breaks the
balance (Figure~\ref{fig:linear-regime}d). Penalizing only the normal component of the mass-flux
jump makes discrete linear geostrophic balance exact for every $\beta$
(Proposition~\ref{prop:geobalance}), for states built from a continuous streamfunction, which the
discrete spaces of the present meshes contain beyond the constants from $p=4$, and, with the
energy-conjugate pairing, keeps the penalty dissipative in the nonlinear energy budget up to a
projection defect (Proposition~\ref{prop:energy}). The tangential jump is left to the upwind weak
curl, whose single-valued face trace conserves total absolute vorticity exactly
(Proposition~\ref{prop:vorticity}), which the element-wise vorticity does not, while the
rotational term enters the energy budget only through a term bilinear in the projection errors,
for any vorticity reconstruction (Proposition~\ref{prop:vort-energy}).

The experiments on planar Voronoi meshes confirm the theory and show the robustness to grid
irregularity that motivates the method. The depth error decreases at the formal rate $p+1$ up to
$p=4$ in the linear regime and, on regular, irregular quasi-uniform and locally refined meshes
alike, in the nonlinear steady states, so the order does not depend on the cell shape. Degrading
the cell geometry at fixed resolution changes the error by at most 1.2\,\%, and
local refinement resolves finer scales where the cells are small without imprinting the change of
cell size on the solution, in the steady states or in the unstable jet.
On the same meshes the depth error of the zonal balance with the TRSK finite-volume scheme
decreases at only about first order on the quasi-uniform family, grows by more than an order of
magnitude under distortion, and is barely smaller in the refined region than in the coarse
background. The consistent variant of TRSK~\citep{Peixoto2016} is less sensitive to the cell
shape but has its largest errors in the transition band of the refinement. Both finite-volume
schemes also handle poorly the slightly obtuse triangles in the Delaunay triangulation of the
finest quasi-uniform mesh, while PolyDG, which uses no dual mesh, keeps the order of its depth
error on that mesh. In the linear regime the energy is conserved without
penalty up to the time-integration error, and the nonlinear solver reduces to the linear one at
small amplitude.

High order pays off on the unstable jet. At a similar number of unknowns the higher degree is far
more accurate, as $p=3$ on 4096 cells forms the vortices that $p=1$ misses on 16384 cells, and
$p=2$ on 16384 cells resolves the filaments better than $p=1$ on 65536 cells with half the
unknowns. With a penalty the energy decreases monotonically in every run, by $3\times10^{-2}$ at
$p=1$ and only $2\times10^{-6}$ at $p=4$ by day 10 at $\beta=0.5$, and total absolute vorticity is
conserved to roundoff.

The nonlinear scheme needs a penalty, although its linearization does not; however, it does not need a tuned one.
Without penalty the jet diverges within a day at $p=1$, 3 and 4 and fills with grid-scale noise at
$p=2$, whereas any $\beta\ge0.1$ keeps it free of noise at every order, and above this value the
solution barely depends on $\beta$. An unconditional nonlinear energy estimate remains open for the
present scheme, although building the fluxes from projected states, with the rotational term in
mass-flux form, would remove $\mathcal R_\elem$, $\mathcal A_F$ and $\mathcal D_F$
(Remark~\ref{rem:projected}).

The implementation is also suited to parallel computing. Each MPI rank exchanges a single layer of
ghost cells once per Runge--Kutta stage and solves the block-diagonal mass matrix without
communication. Within a node of 48 cores it scales close to ideal, with a parallel efficiency of
about 90\% for $p=2$ to 4, and beyond one node the efficiency decreases because of the
communication between nodes, less so at higher degree, since the work per step grows faster with
$p$ than the communication time.

These results make PolyDG a strong candidate for the dynamical cores of weather and climate models
on polygonal spherical grids. The next steps are the spherical geometry, with curved polygonal
elements on spherical Voronoi meshes, and the coupling of the discretization to dynamical cores built on
the same meshes, such as MPAS and MONAN.

\appendix

\section{Cost comparison for quadrature-free assembly}
\label{app:qfree}

Every integrand appearing in~\eqref{eq:dg-weak-eta}--\eqref{eq:dg-weak-mom} is in fact
polynomial. The continuity term $\eta_h\uvec_h\cdot\grad\phi_h$ and the Bernoulli term
$B_h\,\dive\vvec_h$ have degree $3p-1$. The rotational term
$(\zeta_h+f)\,\uvec_h^{\perp}\!\cdot\vvec_h$ has degree $3p-1$ with the element-wise
vorticity~\eqref{eq:vort-elementwise}, which lies in $\Poly^{p-1}(\elem)$, and degree $3p$
with the weak curl~\eqref{eq:weakcurl}, which lies in $\Poly^{p}(\elem)$. The face integrands,
central and penalty terms alike, have degree $3p$, the coefficients $\alpha/g$ and
$\alpha/\bar\eta_F$ being facewise constants. A quadrature-free assembly of the full
nonlinear residual therefore requires monomial moments up to degree $3p$. A
non-polynomial bottom topography is the one exception, and is restored to this
setting by pre-projecting $b$ into $\Vhp$ once at set-up.
With $N_q=\tfrac12(q+1)(q+2)$ the number of monomials of degree at most $q$, $m_{\elem}$ the
number of faces of $\elem$ and $n_q$ the number of quadrature points per sub-triangle, bilinear
forms such as the mass matrix cost $\mathcal{O}(N_p^{2}N_{2p})$ operations quadrature-free
against $\mathcal{O}(m_{\elem} n_q N_p^{2})$ by sub-triangulation. The nonlinear residual
consists instead of linear forms, for which quadrature needs a single basis index while a
direct quadrature-free expansion of products of discrete fields costs
$\mathcal{O}(N_p^{3}N_{3p})$, so it is assembled by sub-triangulation.
Contracting the field coefficients before the geometric moments could make quadrature-free
assembly competitive there, but this is not implemented, so quadrature-free integration is
confined to the set-up, where the bilinear forms are assembled once (Section~\ref{sec:time}).

\section*{Declaration of competing interest}
The authors declare that they have no known competing financial interests or personal relationships that could have appeared to influence the work reported in this paper.

\section*{Data availability}
The \VULPES source code is available at
\url{https://github.com/vulpeslib/vulpes}, with documentation at
\url{https://vulpeslib.github.io}. The numerical experiments use \VULPES version 1.0.0,
archived at \url{https://doi.org/10.5281/zenodo.24977270}. The Voronoi meshes used in the
numerical experiments are available at
\url{https://users.ime.usp.br/~pedrosp/meshes/2027-polyDGpaper/}, generated with
VoronoiMeshes.jl, available at
\url{https://github.com/CGFD-USP/VoronoiMeshes.jl}. The Finite Volume runs use VoronoiShallowWater.jl,
available at \url{https://github.com/CGFD-USP/VoronoiShallowWater.jl}.
The configurations, scripts and output data of the numerical experiments are
available from the corresponding author on reasonable request.

\section*{Acknowledgements}
The authors thank Kieran Ricardo (Australian National University) and David Lee
(Bureau of Meteorology, Australia) for helpful discussions on the design of the
formulation. We also thank Luca Bonaventura (Politecnico di Milano) for discussions on DG and Martin Schreiber (Universit\'e Grenoble Alpes) for suggestions
to improve the performance of the code.
We are grateful to all developers of \VULPES, whose work on the library made this
implementation possible.
The authors acknowledge the computing resources of the NEMESIS and KAMI high-performance computing clusters at the Department of Mathematics of Politecnico di Milano.
The NEMESIS cluster was funded by the ERC Synergy Grant NEMESIS.
The KAMI cluster was funded by MUR grant Dipartimento di Eccellenza 2023-2027.
We also acknowledge the computing resources of the YBYTU server at the Instituto de
Matem\'atica e Estat\'istica, Universidade de S\~ao Paulo, funded by FAPESP [grant number
2021/06176-0].

\section*{Funding}
P.S.P.\ acknowledges the financial support of the S\~ao Paulo Research Foundation (FAPESP)
[grant numbers 2021/06176-0 and 2025/02678-1] and of the Brazilian National Council for Scientific and
Technological Development (CNPq) [process 301553/2026-2].
F.A.V.B.\ acknowledges the financial support of FAPESP [grant number 2023/00447-7].
I.F.\ and P.F.A.\ received funding from the European Union through the ERC Synergy Grant NEMESIS
[project number 101115663]. Views and opinions expressed are
however those of the authors only and do not necessarily reflect those of the
European Union or the European Research Council Executive Agency. Neither the
European Union nor the granting authority can be held responsible for them.
I.F.\ and P.F.A.\ are members of INdAM-GNCS.
The present research is part of the activities of the Dipartimento di Eccellenza 2023--2027 grant, funded by MUR.
The funding sources had no involvement in the study design, in the collection,
analysis and interpretation of data, in the writing of the report or in the
decision to submit the article for publication.

\printcredits

\section*{Declaration of generative AI and AI-assisted technologies in the manuscript preparation process}
During the preparation of this work the authors used Claude (Anthropic) to
review and edit manuscript text, to verify cross-references against the paper's own
propositions and equations, and to
validate descriptions of the numerical implementation against the source
code. After using this tool, the authors reviewed and edited the content as
needed and take full responsibility for the content of the published article.

\bibliographystyle{elsarticle-num}
\bibliography{references}

\end{document}